\documentclass[12pt,reqno]{amsart}

\usepackage[utf8]{inputenc}
\usepackage{textcomp}
\IfFileExists{newpxtext.sty}{\usepackage[T1]{fontenc}\usepackage{newpxtext}}{}
\usepackage{amsmath, amsfonts, amssymb, amsthm}
\IfFileExists{newpxmath.sty}{\usepackage{newpxmath}}{}
\usepackage{mathtools}
\usepackage{microtype}

\usepackage{geometry}
\usepackage[dvipsnames,svgnames,x11names]{xcolor}
\usepackage{hyperref}
\hypersetup{
	colorlinks=true,
	breaklinks=true,
	urlcolor=NavyBlue,
	linkcolor=Fuchsia,
	citecolor=ForestGreen
}

\numberwithin{equation}{section}
\allowdisplaybreaks

\theoremstyle{plain}
\newtheorem{theorem}{Theorem}[section]
\newtheorem{lemma}[theorem]{Lemma}
\newtheorem{proposition}[theorem]{Proposition}
\newtheorem{corollary}[theorem]{Corollary}

\begin{document}

\title[Sharp Hardy-Rellich inequalities with remainder terms on cones]{Sharp Hardy-Rellich inequalities with remainder terms on cones and for antisymmetric functions}

 \author{Nguyen Anh Dao}
 \address{Nguyen Anh Dao: School of Economic Mathematics and Statistics\\
 University of Economics Ho Chi Minh City (UEH)\\
 Ho Chi Minh City, Vietnam}
 \email{anhdn@ueh.edu.vn}

 \author{Anh Xuan Do}
 \address{Anh Xuan Do: Department of Mathematics, University of Connecticut, Storrs, CT
 06269, USA}
 \email{anh.do@uconn.edu}

 \author{Nguyen Tuan Duy}
 \address{Nguyen Tuan Duy: Faculty of Data Science, University of Finance -- Marketing, Vietnam\\
 \href{https://orcid.org/0000-0002-5685-6719}{https://orcid.org/0000-0002-5685-6719}}
 \email{nguyenduy@ufm.edu.vn}
 \thanks{Corresponding author: Nguyen Tuan Duy}

\date{\today}

\begin{abstract}
Let $C_{\Sigma}$ be the cone in $\mathbb{R}^{N}$ generated by a domain
$\Sigma$ of the unit sphere. We study the Hardy-Rellich inequality with
remainder term
\[
\int_{C_{\Sigma}}|x|^{\alpha}|\Delta u|^{2}dx\geq-s\int_{C_{\Sigma}}%
|x|^{\alpha-2}|\nabla u|^{2}dx+K\int_{C_{\Sigma}}|x|^{\alpha-4}|u|^{2}dx
\]
for functions which vanish on the boundary of the cone and which may be
orthogonal to some eigenspaces of the Laplace-Beltrami operator on $\Sigma$.
For all $\alpha,s\in\mathbb{R}$, we find the best constant $K$. As a
consequence, we show that the Schmincke-type inequality on cones, in which
$K$ is an explicit linear function of $s$, holds if and only if $s$ is larger
than or equal to an explicit number. This number only depends on the two
smallest eigenvalues. On $\mathbb{R}^{N}$, this shows that the ranges of $s$
found by Gesztesy, Pang, Parmentier and Stanfill are optimal. Moreover, we show
that the zero order constant in the Schmincke-type inequality of Berchio and
Caldiroli is optimal. We then
study the improvements of the optimal Hardy-Rellich inequality on cones in
which the constant of the first order term is enlarged and a zero order term
is subtracted. We show that such improvements exist if and only if the
optimal Hardy-Rellich constant is attained only at the smallest eigenvalue.
In this case, we determine the largest possible constant of the first order
term, and we show that the constant of the zero order term is uniquely
determined by the constant of the first order term. In particular, when
$\alpha=0$ and the cone is $\mathbb{R}^{N}\setminus\{0\}$, there is no such
improvement in dimensions $N=2,3,4$. For partially antisymmetric functions,
which describe fermionic systems, the situation is different: we obtain
sharp Schmincke-type inequalities, and we show that the improved
Hardy-Rellich inequality holds in every dimension $N\geq3$, with explicit
optimal constants. We also give sharp inequalities on the
half-space, and an identity for the versions with the radial derivative and
the radial Laplacian. Our approach is based on the Emden-Fowler
transform, which reduces all these inequalities to the nonnegativity of
explicit quadratic polynomials in one variable.
\end{abstract}


\maketitle

\section{Introduction}\label{S1}

The Rellich inequality \cite{Rel54} states that for $u\in C_{0}^{\infty}\left(
\mathbb{R}^{N}\right)  $, $N\geq5$:%
\begin{equation}
\int_{\mathbb{R}^{N}}|\Delta u|^{2}dx\geq\frac{N^{2}(N-4)^{2}}{16}%
\int_{\mathbb{R}^{N}}\frac{|u|^{2}}{|x|^{4}}dx. \label{1.1}%
\end{equation}
It is the second order version of the classical Hardy inequality. The power
weighted version of (\ref{1.1}) was obtained by Caldiroli and Musina
\cite{CM12}. More precisely, for $\alpha\in\mathbb{R}$ and $u\in C_{0}%
^{\infty}\left(  \mathbb{R}^{N}\setminus\{0\}\right)  $, $N\geq2$:%
\begin{equation}
\int_{\mathbb{R}^{N}}|x|^{\alpha}|\Delta u|^{2}dx\geq\min_{k\geq0}\left(
k(k+N-2)+\gamma_{\alpha}\right)  ^{2}\int_{\mathbb{R}^{N}}|x|^{\alpha
-4}|u|^{2}dx, \label{1.2}%
\end{equation}
where $\gamma_{\alpha}=\left(  \frac{N-2}{2}\right)  ^{2}-\left(  \frac
{\alpha-2}{2}\right)  ^{2}$. The constant in (\ref{1.2}) is optimal.

Another inequality, which is between the weighted Hardy inequality and
(\ref{1.2}), is the Hardy-Rellich inequality%
\begin{equation}
\int_{\mathbb{R}^{N}}|x|^{\alpha}|\Delta u|^{2}dx\geq A_{N,\alpha}%
\int_{\mathbb{R}^{N}}|x|^{\alpha-2}|\nabla u|^{2}dx,\qquad u\in C_{0}^{\infty
}(\mathbb{R}^{N}\setminus\{0\}). \label{1.3}%
\end{equation}
When $\alpha=0$, it was proved by Tertikas and Zographopoulos \cite{TZ07} for
$N\geq5$ with $A_{N,0}=\frac{N^{2}}{4}$. It was proved by Beckner
\cite{Bec08} and by Ghoussoub and Moradifam \cite{GM11, GM13} for $N\geq3$,
with $A_{4,0}=3$ and $A_{3,0}=\frac{25}{36}$. See also Cazacu \cite{Caz20}.
The optimal constant $A_{N,\alpha}$ in the weighted case was found in
\cite{GM11} under some conditions on $\alpha$, and then for all $\alpha$ in
\cite{CCF22, GPPS25}. Recently, Berchio and Caldiroli \cite{BC25} studied
(\ref{1.3}) on cones by using the Emden-Fowler transform. This transform was
used before in \cite{CM12, CM13} for (\ref{1.2}). In \cite{BC25}, the authors
found the optimal constant for functions which vanish on the boundary of the
cone. They also considered functions which are orthogonal to some eigenspaces
of the Laplace-Beltrami operator. Such functions appear in a natural way in
mathematical physics. The wave functions of fermionic systems are
antisymmetric, and antisymmetric functions have no spherical harmonics of low
degree. The Hardy inequality for antisymmetric functions was proved by
Hoffmann-Ostenhof and Laptev \cite{HOL21}. See also Frank, Hoffmann-Ostenhof,
Laptev and Solovej \cite{FHLS24} for Hardy inequalities for large fermionic
systems, and Lundholm, Nam and Portmann \cite{LNP16} for Hardy-Lieb-Thirring-type inequalities for interacting systems. Sharp Hardy-Rellich inequalities
for partially antisymmetric functions were obtained by Jin, Tang, Fan and Yu
\cite{JTFY}. They also related these inequalities to Hardy-Rellich
inequalities on the half-space. In \cite{LamLe}, the authors studied
Hardy-Rellich-type inequalities with general radial weights on the classes of
functions whose spherical harmonics of degree less than $k$ vanish. They
showed that every such inequality which holds for radial functions can be
improved on these classes by an explicit weight depending on $k$.

Ghoussoub and Moradifam \cite{GM11, GM13} introduced the notion of Bessel
pairs to study Hardy and Hardy-Rellich inequalities. Hardy-Rellich identities
with Bessel pairs were established in \cite{DLT19}. A symmetrization
principle and symmetry breaking results for weighted Hardy-Rellich
inequalities were obtained in \cite{DLL24}. See also Flynn, Lam and Lu
\cite{FLL22} and Nguyen \cite{NVH1, NVH20} for Hardy- and Rellich-type
inequalities on hyperbolic spaces, Cartan-Hadamard manifolds and homogeneous
groups, and \cite{DLP22} for Hardy-type inequalities with spherical
derivatives. Second order uncertainty principles and second order
Caffarelli-Kohn-Nirenberg inequalities were studied in \cite{CFL22, CFL23}
and by Duong and Nguyen \cite{DN25a, DN25b}. The factorization method was
developed by Gesztesy and Littlejohn \cite{GL18} and by Lam, Lu and Zhang
\cite{LLZ19} (see also \cite{DDDL}). For Hardy-type inequalities on half-spaces
and on other domains of cone type, we refer the reader to Lu and Yang
\cite{LY19}, to \cite{DDDL, DLP21, LLZ19}, and to the references therein.

Another type of inequality goes back to Schmincke \cite{Sch72}. Let
$\alpha\in\mathbb{R}$. For which $s$ does the inequality%
\begin{equation}
\begin{split}
\int_{\mathbb{R}^{N}}|x|^{\alpha}|\Delta u|^{2}dx  &  \geq-s\int
_{\mathbb{R}^{N}}|x|^{\alpha-2}|\nabla u|^{2}dx\\
&  +\left(  \frac{N+\alpha-4}{4}\right)  ^{2}\left(  (N-\alpha)^{2}+4s\right)
\int_{\mathbb{R}^{N}}|x|^{\alpha-4}|u|^{2}dx
\end{split}
\label{1.4}%
\end{equation}
hold for all $u\in C_{0}^{\infty}\left(  \mathbb{R}^{N}\setminus\{0\}\right)
$? When $s=0$, (\ref{1.4}) is a weighted Rellich inequality. When
$s=-\frac{(N-\alpha)^{2}}{4}$, it is a weighted Hardy-Rellich inequality. See
also Bennett \cite{Ben89} and Gesztesy and Littlejohn \cite{GL18}. By using
factorizations with the Laplace-Beltrami operator, Gesztesy, Pang, Parmentier
and Stanfill \cite[Theorem 3.16]{GPPS25} proved that (\ref{1.4}) holds if%
\begin{equation}
\begin{cases}
s\geq-\dfrac{(N-2)^{2}+(\alpha-2)^{2}}{2} & \text{when }(\alpha-2)^{2}\leq
N-1,\\[2mm]
s\geq1-N-\dfrac{(N-2)^{2}-(\alpha-2)^{2}}{2} & \text{when }(\alpha-2)^{2}>N-1.
\end{cases}
\label{1.5}%
\end{equation}
As far as we know, the optimality of these ranges has not been studied. Also, when
$N=3$ and $\alpha=0$, the authors in \cite[Theorem 3.19]{GPPS25} showed that
one can take smaller values of $s$ if the constant of the zero order term in
(\ref{1.4}) is changed. On cones $C_{\Sigma}$ generated by a domain
$\Sigma\subseteq\mathbb{S}^{N-1}$, $N\geq3$, Berchio and Caldiroli
\cite[Theorem 2.8]{BC25} used the Kelvin transform to prove the
Schmincke-type inequality%
\[
\int_{C_{\Sigma}}|x|^{\alpha}|\Delta u|^{2}dx\geq\mu_{4-\alpha}(\Sigma
;\Lambda)\left[  \int_{C_{\Sigma}}|x|^{\alpha-2}|\nabla u|^{2}dx+(N-2)(2-\alpha
)\int_{C_{\Sigma}}|x|^{\alpha-4}|u|^{2}dx\right]  ,
\]
for functions which vanish on the boundary of the cone and satisfy some
orthogonality conditions (see Section \ref{S1.1}). Here $\mu_{4-\alpha}(\Sigma
;\Lambda)$ is the optimal Hardy-Rellich constant on the cone with $\alpha$
replaced by $4-\alpha$, and they showed that it cannot be replaced by a larger
constant. It is natural to ask the following question: for a given $s$, what is the best
constant of the zero order term?

When $\alpha\neq4-N$ and $s<-\frac{(N-\alpha)^{2}}{4}$, the constant of the
zero order term in (\ref{1.4}) is negative. Then (\ref{1.4}) has the form%
\[
\int_{\mathbb{R}^{N}}|x|^{\alpha}|\Delta u|^{2}dx\geq A\int_{\mathbb{R}^{N}%
}|x|^{\alpha-2}|\nabla u|^{2}dx-B\int_{\mathbb{R}^{N}}|x|^{\alpha-4}%
|u|^{2}dx
\]
with $A>\frac{(N-\alpha)^{2}}{4}$ and $B>0$. When $\alpha=0$ and $N\geq5$,
Dan, Ma and Yang \cite{DMY20} proved this inequality with $A=\frac
{N^{2}-4N+8}{2}$ and $B=\frac{(N-4)^{4}}{16}$. See also Dietze and Nam
\cite{DN24} and \cite{DDLL25} for Sobolev interpolation inequalities
involving Hardy and Hardy-Rellich terms. In our recent paper
\cite{DDD}, we showed that the constant $\frac{N^{2}-4N+8}{2}$ is optimal in
the following strong sense. The right hand side above is still larger than or
equal to $\frac{N^{2}}{4}\int_{\mathbb{R}^{N}}\frac{|\nabla u|^{2}}{|x|^{2}%
}dx$. Therefore, this inequality is an improvement of the Hardy-Rellich
inequality. The constant $A$ cannot be enlarged, no matter how large $B$ is,
if we want to keep this property. Moreover, $B$ is determined by $A$. We also
proved in \cite{DDD} similar results for the radial derivative and the radial
Laplacian, and for the second order geometric Rellich inequality on the
half-space. The last one was conjectured in \cite{DLP21}.

The main purpose of this paper is to answer the above questions on cones. We
consider general power weights. We assume that the functions vanish on the
boundary of the cone, and we also allow orthogonality conditions with respect
to the eigenspaces of the Laplace-Beltrami operator. Our main results are as
follows.

First, for all $\alpha$ and $s$, we find explicitly the best constant $K$ in
the inequality%
\[
\int_{C_{\Sigma}}|x|^{\alpha}|\Delta u|^{2}dx\geq-s\int_{C_{\Sigma}%
}|x|^{\alpha-2}|\nabla u|^{2}dx+K\int_{C_{\Sigma}}|x|^{\alpha-4}|u|^{2}dx
\]
(see Theorem \ref{T1}). As a consequence, the Schmincke-type inequality on
cones holds if and only if $s$ is larger than or equal to an explicit number.
This number only depends on the two smallest eigenvalues (see Corollary
\ref{C1}). On $\mathbb{R}^{N}$, this shows that the ranges (\ref{1.5}) are
optimal. When $N=3$ and $\alpha=0$, our result also shows that the constant
of the zero order term in \cite[Theorem 3.19]{GPPS25} can be multiplied by
nine when $-\frac{25}{36}\leq s<-\frac{1}{2}$ (see Corollary \ref{C3}).
Moreover, the Schmincke-type inequality of \cite[Theorem 2.8]{BC25}
corresponds to $s=-\mu_{4-\alpha}(\Sigma;\Lambda)$, and our result shows that
its zero order constant is also optimal (see Corollary \ref{C0}).

Second, we study the improvements of the optimal Hardy-Rellich inequality in
the sense of \cite{DMY20, DDD}. We show that such improvements exist if and
only if the optimal Hardy-Rellich constant is attained only at the smallest
eigenvalue. In this case, we determine the largest possible constant of the
first order term, and we show that it uniquely determines the constant of
the zero order term (see Theorem \ref{T2}). In
particular, when $\alpha=0$ and the cone is $\mathbb{R}^{N}\setminus\{0\}$,
such improvements exist if and only if $N\geq5$. We also give explicit
results on the whole space and on the half-space (see Corollaries \ref{C2}%
--\ref{C4}). For
partially antisymmetric functions, the improvements exist in every dimension
$N\geq3$, and we compute the optimal constants (see Corollary \ref{C5}).

Third, for the radial derivative and the radial Laplacian, we prove an
identity which holds on every cone and for every $\alpha$. This identity gives
all the sharp inequalities of this type (see Theorem \ref{T3}).

Our main tool is the Emden-Fowler transform. It changes the problem on the
cone into a problem with constant coefficients on a cylinder. Then we use the
eigenfunctions of the Laplace-Beltrami operator to reduce the problem to a
family of one-dimensional problems. By Plancherel's theorem, these
one-dimensional problems are equivalent to the nonnegativity of some quadratic
polynomials on $[0,\infty)$ (see Proposition \ref{P1}). This reduction gives
sharp results in all cases. It also explains why the dimension conditions in
\cite{DMY20, DDD, TZ07} appear. Our approach also gives short proofs of the
optimal Rellich and Hardy-Rellich constants on cones obtained in \cite{BC25,
CM12, CM13}, and it recovers the Schmincke-type inequality of \cite[Theorem
2.8]{BC25}.

\subsection{Notation}\label{S1.1}

We use the notation of \cite{BC25}. Let $N\geq2$. Let $\Sigma\subseteq
\mathbb{S}^{N-1}$ be either the whole sphere, or a proper subdomain of
$\mathbb{S}^{N-1}$ with boundary of class $C^{2,\theta}$ for some $\theta
\in(0,1)$. In \cite{BC25}, the boundary is only of class $C^{2}$. We assume a
little more regularity, so that the eigenfunctions below are of class $C^{2}$
up to the boundary. We denote by%
\[
C_{\Sigma}=\left\{  x\in\mathbb{R}^{N}\setminus\{0\}:\frac{x}{|x|}\in
\Sigma\right\}
\]
the corresponding cone. Note that $C_{\mathbb{S}^{N-1}}=\mathbb{R}%
^{N}\setminus\{0\}$, and that $C_{\Sigma}$ is a half-space when $\Sigma$ is a
half-sphere. Let $\Lambda_{\Sigma}\subset\lbrack0,\infty)$ be the spectrum of
the Laplace-Beltrami operator $-\Delta_{\sigma}$ in $H_{0}^{1}(\Sigma)$ (in
$H^{1}(\mathbb{S}^{N-1})$ when $\Sigma=\mathbb{S}^{N-1}$), and let
$H_{\lambda}$ be the eigenspace corresponding to $\lambda\in\Lambda_{\Sigma}$.
We fix an orthonormal basis $\left\{  \varphi_{j}\right\}  _{j\geq1}$ of
$L^{2}(\Sigma)$ such that $-\Delta_{\sigma}\varphi_{j}=\lambda_{j}\varphi
_{j}$. By elliptic regularity, $\varphi_{j}\in C^{2}(\overline{\Sigma})$ and
$\varphi_{j}=0$ on $\partial\Sigma$. When $\Sigma=\mathbb{S}^{N-1}$, the
numbers $\lambda_{j}$ are the numbers $k(k+N-2)$, $k\geq0$.

As in \cite{BC25}, we define%
\[
C_{0}^{2}(C_{\Sigma})=\left\{  u\in C^{2}\left(  \overline{C_{\Sigma}%
}\setminus\{0\}\right)  :u=0\text{ on }\partial C_{\Sigma},\ u=0\text{ in
neighborhoods of }0\text{ and }\infty\right\}  .
\]
For a nonempty subset $\Lambda$ of $\Lambda_{\Sigma}$, we define%
\[
C_{0}^{2}(C_{\Sigma};\Lambda)=\left\{  u\in C_{0}^{2}(C_{\Sigma}):\int
_{\Sigma}u(r\sigma)\varphi(\sigma)d\sigma=0\text{ for all }r>0,\ \varphi\in
H_{\lambda},\ \lambda\in\Lambda_{\Sigma}\setminus\Lambda\right\}  .
\]
Note that $C_{0}^{2}(C_{\Sigma};\Lambda_{\Sigma})=C_{0}^{2}(C_{\Sigma})$, and
that $C_{0}^{2}(C_{\Sigma})=C_{c}^{2}(\mathbb{R}^{N}\setminus\{0\})$ when
$\Sigma=\mathbb{S}^{N-1}$. The class $C_{0}^{2}(C_{\Sigma})$ corresponds to
the Navier case in \cite{BC25}. Its functions vanish on $\partial C_{\Sigma}$,
but their derivatives need not. As usual, $C_{0}^{\infty}%
(\Omega)$ and $C_{c}^{2}(\Omega)$ denote the spaces of smooth, respectively
$C^{2}$, functions with compact support in the open set $\Omega$. We only
consider real valued functions. The complex valued case follows by
considering the real part and the imaginary part.

For $\alpha\in\mathbb{R}$, we set as in \cite{BC25}%
\begin{equation}
\gamma_{\alpha}=\left(  \frac{N-2}{2}\right)  ^{2}-\left(  \frac{\alpha-2}%
{2}\right)  ^{2},\quad\overline{\gamma}_{\alpha}=\left(  \frac{N-2}{2}\right)
^{2}+\left(  \frac{\alpha-2}{2}\right)  ^{2},\quad\widehat{\gamma}_{\alpha
}=\frac{N+\alpha-4}{2}. \label{1.6}%
\end{equation}
For a nonempty subset $\Lambda$ of $\Lambda_{\Sigma}$, we let $\lambda
_{\Lambda}=\min\Lambda$, and we let $\lambda_{\Lambda}^{+}$ be the second
smallest element of $\Lambda$. If $\Lambda$ has only one element, we set
$\lambda_{\Lambda}^{+}=+\infty$. We also set%
\begin{equation}
A_{\alpha}(\Sigma;\Lambda)=\min\left\{  2\left(  \lambda_{\Lambda}%
+\overline{\gamma}_{\alpha}\right)  ,\ \lambda_{\Lambda}+\lambda_{\Lambda}%
^{+}+2\gamma_{\alpha}\right\}  , \label{1.7}%
\end{equation}
and, for $\lambda\geq0$ and $s\in\mathbb{R}$,%
\begin{equation}
k_{\lambda}(s)=\left(  \lambda+\gamma_{\alpha}\right)  ^{2}+\left(
\lambda+\widehat{\gamma}_{\alpha}^{2}\right)  s-\frac{1}{4}\left[  \left(
2\lambda+2\overline{\gamma}_{\alpha}+s\right)  _{-}\right]  ^{2},
\label{1.8}%
\end{equation}
where $t_{-}=\max\{-t,0\}$. Finally, as in \cite{DDD, DLT19}, $\mathcal{R}%
=\frac{x}{|x|}\cdot\nabla$ is the radial derivative and $\mathcal{R}%
_{2}=\mathcal{R}\circ\mathcal{R}+\frac{N-1}{|x|}\mathcal{R}$ is the radial
Laplacian.

\subsection{Main results}

Our first result gives, for every $s$, the best constant $K$ in the
inequality (\ref{1.9}) below.

\begin{theorem}
\label{T1}Let $\alpha,s,K\in\mathbb{R}$ and let $\Lambda$ be a nonempty subset
of $\Lambda_{\Sigma}$. Then%
\begin{equation}
\int_{C_{\Sigma}}|x|^{\alpha}|\Delta u|^{2}dx\geq-s\int_{C_{\Sigma}%
}|x|^{\alpha-2}|\nabla u|^{2}dx+K\int_{C_{\Sigma}}|x|^{\alpha-4}|u|^{2}dx
\label{1.9}%
\end{equation}
holds for all $u\in C_{0}^{2}(C_{\Sigma};\Lambda)$ if and only if%
\[
K\leq\min_{\lambda\in\Lambda}k_{\lambda}(s).
\]
Moreover, for every $s\in\mathbb{R}$,%
\[
\min_{\lambda\in\Lambda}k_{\lambda}(s)\leq\left(  \lambda_{\Lambda}%
+\gamma_{\alpha}\right)  ^{2}+\left(  \lambda_{\Lambda}+\widehat{\gamma
}_{\alpha}^{2}\right)  s,
\]
and the equality holds if and only if $s\geq-A_{\alpha}(\Sigma;\Lambda)$.
\end{theorem}

We note that the minimum above exists since $\Lambda$ is discrete and
$k_{\lambda}(s)\rightarrow\infty$ as $\lambda\rightarrow\infty$. When $s=0$,
we have $2\lambda+2\overline{\gamma}_{\alpha}\geq0$. Therefore $\min
_{\lambda\in\Lambda}k_{\lambda}(0)=\min_{\lambda\in\Lambda}(\lambda
+\gamma_{\alpha})^{2}$, which is the optimal Rellich constant on cones in
\cite{CM12, CM13}. Also, when $\lambda_{\Lambda}+\widehat{\gamma}_{\alpha}%
^{2}>0$, the largest $-s$ such that $\min_{\lambda\in\Lambda
}k_{\lambda}(s)\geq0$ is the optimal Hardy-Rellich constant on cones in
\cite{BC25} (see also Lemma \ref{L5} below).

The second part of Theorem \ref{T1} gives the exact range of the
Schmincke-type inequalities on cones.

\begin{corollary}
\label{C1}Let $\alpha,s\in\mathbb{R}$ and let $\Lambda$ be a nonempty subset
of $\Lambda_{\Sigma}$. Then the inequality%
\begin{align}
\int_{C_{\Sigma}}|x|^{\alpha}|\Delta u|^{2}dx  &  \geq-s\int_{C_{\Sigma}%
}|x|^{\alpha-2}|\nabla u|^{2}dx\label{1.10}\\
&  +\left[  \left(  \lambda_{\Lambda}+\gamma_{\alpha}\right)  ^{2}+\left(
\lambda_{\Lambda}+\widehat{\gamma}_{\alpha}^{2}\right)  s\right]
\int_{C_{\Sigma}}|x|^{\alpha-4}|u|^{2}dx\nonumber
\end{align}
holds for all $u\in C_{0}^{2}(C_{\Sigma};\Lambda)$ if and only if
$s\geq-A_{\alpha}(\Sigma;\Lambda)$. In this case, the constant of the zero
order term in (\ref{1.10}) is optimal. Moreover, for all $u\in C_{0}%
^{2}(C_{\Sigma};\Lambda)$, we have%
\begin{align}
&  \int_{C_{\Sigma}}|x|^{\alpha}|\Delta u|^{2}dx+s\int_{C_{\Sigma}%
}|x|^{\alpha-2}|\nabla u|^{2}dx-\left[  \left(  \lambda_{\Lambda}%
+\gamma_{\alpha}\right)  ^{2}+\left(  \lambda_{\Lambda}+\widehat{\gamma
}_{\alpha}^{2}\right)  s\right]  \int_{C_{\Sigma}}|x|^{\alpha-4}%
|u|^{2}dx\nonumber\\
&  =\int_{C_{\Sigma}}|x|^{\alpha}\left\vert \mathcal{R}_{2}u+(\alpha
-2)\frac{\mathcal{R}u}{|x|}+\widehat{\gamma}_{\alpha}^{2}\frac{u}{|x|^{2}%
}\right\vert ^{2}dx\label{1.11}\\
&  +\left(  2\lambda_{\Lambda}+2\overline{\gamma}_{\alpha
}+s\right)  \int_{C_{\Sigma}}|x|^{\alpha-2}\left\vert \mathcal{R}%
u+\widehat{\gamma}_{\alpha}\frac{u}{|x|}\right\vert ^{2}dx\nonumber\\
&  +\sum_{j\in I_{\Lambda}}\left(  \lambda_{j}-\lambda_{\Lambda}\right)
\int_{\mathbb{R}}\left[  2|y_{j}^{\prime}|^{2}+\left(  \lambda_{j}%
+\lambda_{\Lambda}+2\gamma_{\alpha}+s\right)  |y_{j}|^{2}\right]
dt,\nonumber
\end{align}
where $I_{\Lambda}=\{j:\lambda_{j}\in\Lambda\}$ and $y_{j}$ is defined in
(\ref{2.2}) below. When $s\geq-A_{\alpha}(\Sigma;\Lambda)$, all the terms on
the right hand side of (\ref{1.11}) are nonnegative.
\end{corollary}

The first number in (\ref{1.7}) is the smaller one if and only if%
\begin{equation}
\lambda_{\Lambda}^{+}-\lambda_{\Lambda}\geq(\alpha-2)^{2}, \label{1.12}%
\end{equation}
since $2\overline{\gamma}_{\alpha}-2\gamma_{\alpha}=(\alpha-2)^{2}$. When
$\Sigma=\mathbb{S}^{N-1}$ and $\Lambda=\Lambda_{\Sigma}$, we have
$\lambda_{\Lambda}=0$ and $\lambda_{\Lambda}^{+}=N-1$. Then the constant of
the zero order term in (\ref{1.10}) is exactly the one in (\ref{1.4}), and
(\ref{1.12}) becomes $(\alpha-2)^{2}\leq N-1$. Therefore, Corollary \ref{C1}
shows that the two ranges in (\ref{1.5}) are not only sufficient but also
necessary for (\ref{1.4}).

We now apply Theorem \ref{T1} to the Schmincke-type inequality of Berchio
and Caldiroli \cite[Theorem 2.8]{BC25}. Note that $\gamma_{4-\alpha
}=\gamma_{\alpha}$ and $\widehat{\gamma}_{4-\alpha}=\frac{N-\alpha}{2}$. If
$\lambda_{\Lambda}+\left(  \frac{N-\alpha}{2}\right)  ^{2}>0$, we set, as in
\cite{BC25},%
\[
\mu_{4-\alpha}(\Sigma;\Lambda)=\min_{\lambda\in\Lambda}\frac{(\lambda
+\gamma_{\alpha})^{2}}{\lambda+\left(  \frac{N-\alpha}{2}\right)  ^{2}}.
\]
This assumption only excludes the case $\alpha=N$ and $0\in\Lambda$, in which
the quotient at $\lambda=0$ is not defined (see \cite{BC25} for this case).

\begin{corollary}
\label{C0}Let $\alpha\in\mathbb{R}$ and let $\Lambda$ be a nonempty subset of
$\Lambda_{\Sigma}$ such that $\lambda_{\Lambda}+\left(  \frac{N-\alpha}%
{2}\right)  ^{2}>0$. Then, for $s=-\mu_{4-\alpha}(\Sigma;\Lambda)$, the best
constant in (\ref{1.9}) is%
\[
\min_{\lambda\in\Lambda}k_{\lambda}(s)=(N-2)(2-\alpha)\mu_{4-\alpha}%
(\Sigma;\Lambda).
\]
In particular, for all $u\in C_{0}^{2}(C_{\Sigma};\Lambda)$,%
\[
\int_{C_{\Sigma}}|x|^{\alpha}|\Delta u|^{2}dx\geq\mu_{4-\alpha}(\Sigma
;\Lambda)\left[  \int_{C_{\Sigma}}|x|^{\alpha-2}|\nabla u|^{2}dx+(N-2)(2-\alpha
)\int_{C_{\Sigma}}|x|^{\alpha-4}|u|^{2}dx\right]  ,
\]
and, once the constant of the first order term is fixed, the constant
$(N-2)(2-\alpha)\mu_{4-\alpha}(\Sigma;\Lambda)$ of the zero order term cannot
be replaced by a larger one. Moreover, for every $C>\mu_{4-\alpha}%
(\Sigma;\Lambda)$, the inequality with $\mu_{4-\alpha}(\Sigma;\Lambda)$
replaced by $C$ does not hold.
\end{corollary}

The inequality and the optimality of $\mu_{4-\alpha}(\Sigma;\Lambda)$ were
proved in \cite[Theorem 2.8]{BC25} for $N\geq3$. Corollary \ref{C0} shows
that this inequality is the case $s=-\mu_{4-\alpha}(\Sigma;\Lambda)$ of
Theorem \ref{T1}, and that its zero order constant is optimal as well. When
$N=2$, we have
$\mu_{4-\alpha}(\Sigma;\Lambda)=\mu_{\alpha}(\Sigma;\Lambda)$ (see
(\ref{1.13}) below), and Corollary \ref{C0} reduces to Lemma \ref{L5}.

\medskip

We now consider improvements of the Hardy-Rellich inequality. Assume that
$\lambda_{\Lambda}+\widehat{\gamma}_{\alpha}^{2}>0$. As in \cite{BC25}, let%
\begin{equation}
\mu_{\alpha}(\Sigma;\Lambda)=\min_{\lambda\in\Lambda}\frac{(\lambda
+\gamma_{\alpha})^{2}}{\lambda+\widehat{\gamma}_{\alpha}^{2}}. \label{1.13}%
\end{equation}
By \cite[Theorem 2.1]{BC25} (see also Lemma \ref{L5} below), $\mu_{\alpha
}(\Sigma;\Lambda)$ is the optimal constant in the Hardy-Rellich inequality%
\[
\int_{C_{\Sigma}}|x|^{\alpha}|\Delta u|^{2}dx\geq\mu_{\alpha}(\Sigma
;\Lambda)\int_{C_{\Sigma}}|x|^{\alpha-2}|\nabla u|^{2}dx,\qquad u\in
C_{0}^{2}(C_{\Sigma};\Lambda).
\]
As in \cite{DDD}, we look for constants $A$ and $B$ such that, for all $u\in
C_{0}^{2}(C_{\Sigma};\Lambda)$,%
\begin{equation}
\int_{C_{\Sigma}}|x|^{\alpha}|\Delta u|^{2}dx\geq A\int_{C_{\Sigma}%
}|x|^{\alpha-2}|\nabla u|^{2}dx-B\int_{C_{\Sigma}}|x|^{\alpha-4}%
|u|^{2}dx\label{1.14}%
\end{equation}
and%
\begin{equation}
A\int_{C_{\Sigma}}|x|^{\alpha-2}|\nabla u|^{2}dx-B\int_{C_{\Sigma}%
}|x|^{\alpha-4}|u|^{2}dx\geq\mu_{\alpha}(\Sigma;\Lambda)\int_{C_{\Sigma}%
}|x|^{\alpha-2}|\nabla u|^{2}dx. \label{1.15}%
\end{equation}
Clearly, $A=\mu_{\alpha}(\Sigma;\Lambda)$ and $B=0$ satisfy (\ref{1.14}) and
(\ref{1.15}). The answer depends on whether the minimum in (\ref{1.13}) is
attained only at $\lambda=\lambda_{\Lambda}$ or not. We will see in Lemma
\ref{L6} that this happens if and only if%
\begin{equation}
\left(  \lambda_{\Lambda}^{+}+\widehat{\gamma}_{\alpha}^{2}\right)  \left(
\lambda_{\Lambda}+\widehat{\gamma}_{\alpha}^{2}\right)  >(\alpha
-2)^{2}\widehat{\gamma}_{\alpha}^{2}, \label{1.16}%
\end{equation}
and that (\ref{1.12}) implies (\ref{1.16}). When $\Lambda$ has only one
element, we have $\lambda_{\Lambda}^{+}=+\infty$, and (\ref{1.16}) is
understood to hold.

\begin{theorem}
\label{T2}Let $\alpha\in\mathbb{R}$ and let $\Lambda$ be a nonempty subset of
$\Lambda_{\Sigma}$ such that $\lambda_{\Lambda}+\widehat{\gamma}_{\alpha}%
^{2}>0$. Write $\mu=\mu_{\alpha}(\Sigma;\Lambda)$.

\begin{enumerate}
\item[(i)] If (\ref{1.16}) holds, then%
\[
\mu=\frac{(\lambda_{\Lambda}+\gamma_{\alpha})^{2}}{\lambda_{\Lambda
}+\widehat{\gamma}_{\alpha}^{2}}<A_{\alpha}(\Sigma;\Lambda),
\]
and (\ref{1.14}) and (\ref{1.15}) hold for all $u\in C_{0}^{2}(C_{\Sigma
};\Lambda)$ if and only if%
\[
\mu\leq A\leq A_{\alpha}(\Sigma;\Lambda)\quad\text{and}\quad B=\left(
A-\mu\right)  \left(  \lambda_{\Lambda}+\widehat{\gamma}_{\alpha}^{2}\right)
.
\]
In particular, for all $u\in C_{0}^{2}(C_{\Sigma};\Lambda)$,%
\begin{align*}
\int_{C_{\Sigma}}|x|^{\alpha}|\Delta u|^{2}dx  &  \geq A_{\alpha}%
(\Sigma;\Lambda)\int_{C_{\Sigma}}|x|^{\alpha-2}|\nabla u|^{2}dx\\
&  -\left(  A_{\alpha}(\Sigma;\Lambda)-\mu\right)  \left(  \lambda_{\Lambda
}+\widehat{\gamma}_{\alpha}^{2}\right)  \int_{C_{\Sigma}}|x|^{\alpha-4}%
|u|^{2}dx\\
&  \geq\mu\int_{C_{\Sigma}}|x|^{\alpha-2}|\nabla u|^{2}dx.
\end{align*}
The constant $A_{\alpha}(\Sigma;\Lambda)$ cannot be enlarged, no matter how
large $B$ is, if we want both (\ref{1.14}) and (\ref{1.15}) to hold. Moreover, $A_{\alpha}%
(\Sigma;\Lambda)=2(\lambda_{\Lambda}+\overline{\gamma}_{\alpha})$ if and only
if (\ref{1.12}) holds. In this case,%
\[
\left(  A_{\alpha}(\Sigma;\Lambda)-\mu\right)  \left(  \lambda_{\Lambda
}+\widehat{\gamma}_{\alpha}^{2}\right)  =p_{\alpha}(\lambda_{\Lambda}),
\]
where, as in \cite[(28)]{BC25},%
\[
p_{\alpha}(\lambda)=\lambda^{2}+\left[  (\alpha-2)^{2}+2\widehat{\gamma
}_{\alpha}^{2}\right]  \lambda+\widehat{\gamma}_{\alpha}^{4}.
\]

\item[(ii)] If (\ref{1.16}) does not hold, then $A=\mu$ and $B=0$ are the only
constants such that (\ref{1.14}) and (\ref{1.15}) hold for all $u\in C_{0}%
^{2}(C_{\Sigma};\Lambda)$.
\end{enumerate}
\end{theorem}

It is worth mentioning that the constant $\kappa_{\alpha}(\Sigma;\Lambda)$ in
\cite[Theorem 4.2]{BC25} is equal to $\frac{1}{4}(2\lambda_{\Lambda
}+2\overline{\gamma}_{\alpha}-\mu)$. Hence, when (\ref{1.12}) holds, we have
$A_{\alpha}(\Sigma;\Lambda)-\mu=4\kappa_{\alpha}(\Sigma;\Lambda)$.

Now we apply Corollary \ref{C1} and Theorem \ref{T2} to the whole space.

\begin{corollary}
\label{C2}Let $\alpha\in\mathbb{R}$.

\begin{enumerate}
\item[(a)] The inequality (\ref{1.4}) holds for all $u\in C_{0}^{\infty
}(\mathbb{R}^{N}\setminus\{0\})$ if and only if%
\[
s\geq-\min\left\{  \frac{(N-2)^{2}+(\alpha-2)^{2}}{2},\ N-1+\frac
{(N-2)^{2}-(\alpha-2)^{2}}{2}\right\}  .
\]
In particular, the ranges (\ref{1.5}) obtained in \cite{GPPS25} are optimal.

\item[(b)] Let $\alpha\neq4-N$, and let $A_{N,\alpha}$ be the optimal constant
in (\ref{1.3}). If $N-1+\left(  \frac{N+\alpha-4}{2}\right)  ^{2}%
>(\alpha-2)^{2}$, then $A_{N,\alpha}=\frac{(N-\alpha)^{2}}{4}$, and the
inequalities%
\begin{align*}
\int_{\mathbb{R}^{N}}|x|^{\alpha}|\Delta u|^{2}dx  &  \geq A\int
_{\mathbb{R}^{N}}|x|^{\alpha-2}|\nabla u|^{2}dx-B\int_{\mathbb{R}^{N}%
}|x|^{\alpha-4}|u|^{2}dx\\
&  \geq\frac{(N-\alpha)^{2}}{4}\int_{\mathbb{R}^{N}}|x|^{\alpha-2}|\nabla
u|^{2}dx
\end{align*}
hold for all $u\in C_{0}^{\infty}(\mathbb{R}^{N}\setminus\{0\})$ if and only
if%
\[
\frac{(N-\alpha)^{2}}{4}\leq A\leq A^{\ast}\quad\text{and}\quad B=\left(
A-\frac{(N-\alpha)^{2}}{4}\right)  \left(  \frac{N+\alpha-4}{2}\right)  ^{2},
\]
where $A^{\ast}$ denotes the minimum in (a). If $N-1+\left(  \frac{N+\alpha-4}%
{2}\right)  ^{2}\leq(\alpha-2)^{2}$, then $A_{N,\alpha}\leq\frac{(N-\alpha
)^{2}}{4}$, and $A=A_{N,\alpha}$, $B=0$ are the only constants such that
(\ref{1.14}) and (\ref{1.15}) hold with $\mu_{\alpha}(\Sigma;\Lambda)$
replaced by $A_{N,\alpha}$, that is, such that the above two inequalities hold with
$\frac{(N-\alpha)^{2}}{4}$ replaced by $A_{N,\alpha}$.

\item[(c)] Let $\alpha=0$. If $N\geq5$, then the constants in (b) are exactly
$\frac{N^{2}}{4}\leq A\leq\frac{N^{2}-4N+8}{2}$ and $B=\left(  A-\frac{N^{2}%
}{4}\right)  \frac{(N-4)^{2}}{4}$. If $N\in\{2,3,4\}$, then $A=A_{N,0}$ and
$B=0$ are the only constants such that the two inequalities in (b) hold
with $\frac{(N-\alpha)^{2}}{4}$ replaced by $A_{N,0}$, where $A_{2,0}%
=0$, $A_{3,0}=\frac{25}{36}$ and $A_{4,0}=3$.
\end{enumerate}
\end{corollary}

Part (c) contains the inequality of Dan, Ma and Yang \cite{DMY20} and the
optimality result in \cite[Theorem 1.3]{DDD}. It also shows that the
condition $N\geq5$ in \cite{DDD} cannot be removed. In dimensions $2$, $3$ and $4$,
the Hardy-Rellich inequality has no improvement of this type. This agrees
with the fact that, in these dimensions, the optimal Hardy-Rellich constant is
attained at the first spherical harmonics. We refer to \cite{DLL24} for more
results on symmetry breaking in weighted Hardy-Rellich inequalities. We also
note that, by the results of \cite{LamLe}, a Hardy-Rellich
inequality which holds for radial functions can always be improved on the
classes of functions without spherical harmonics of low degree. Theorem
\ref{T2} shows that the improvements considered here are of a different
nature. They depend on $\Lambda$ through its two smallest elements, and they
may fail to exist.

Theorem \ref{T1} also gives the best constant for $s<-A_{\alpha}%
(\Sigma;\Lambda)$. When (\ref{1.12}) does not hold, the second smallest
eigenvalue then plays a role. We show this in the case $N=3$ and $\alpha=0$, which was studied in \cite[Theorem 3.19]{GPPS25}.

\begin{corollary}
\label{C3}Let $s\geq-\frac{5}{2}$. The best constant $K$ in the inequality%
\[
\int_{\mathbb{R}^{3}}|\Delta u|^{2}dx\geq-s\int_{\mathbb{R}^{3}}%
\frac{|\nabla u|^{2}}{|x|^{2}}dx+K\int_{\mathbb{R}^{3}}\frac{|u|^{2}}%
{|x|^{4}}dx,\qquad u\in C_{0}^{\infty}(\mathbb{R}^{3}\setminus\{0\}),
\]
is%
\[
K=\left\{
\begin{array}
[c]{ll}%
\dfrac{9+4s}{16} & \text{if }s\geq-\dfrac{1}{2},\\[2mm]
\dfrac{25+36s}{16} & \text{if }-\dfrac{5}{2}\leq s\leq-\dfrac{1}{2}.
\end{array}
\right.
\]
In particular, for $u\in C_{0}^{\infty}(\mathbb{R}^{3}\setminus\{0\})$,%
\[
\int_{\mathbb{R}^{3}}|\Delta u|^{2}dx\geq\frac{5}{2}\int_{\mathbb{R}^{3}%
}\frac{|\nabla u|^{2}}{|x|^{2}}dx-\frac{65}{16}\int_{\mathbb{R}^{3}}%
\frac{|u|^{2}}{|x|^{4}}dx,
\]
and the constant $\frac{65}{16}$ cannot be replaced by a smaller one.
\end{corollary}

For $s\in\lbrack-\frac{25}{36},-\frac{1}{2})$, the constant obtained in
\cite[Theorem 3.19]{GPPS25} is $\frac{25+36s}{144}$. Our constant is nine
times larger. We also note that $\frac{5}{2}=\frac{N^{2}-4N+8}{2}$ when
$N=3$. Therefore the first order constant $\frac{N^{2}-4N+8}{2}$ of
\cite{DMY20} is still valid in dimension
three, but with the constant $\frac{65}{16}$ instead of $\frac{(N-4)^{4}}%
{16}=\frac{1}{16}$. By Corollary \ref{C2}, this inequality is not an
improvement of the Hardy-Rellich inequality.

On the half-space $\mathbb{R}_{+}^{N}=\{x\in\mathbb{R}^{N}:x_{N}>0\}$, the
singularity is on the boundary. The eigenvalues of the half-sphere
$\Sigma=\mathbb{S}^{N-1}\cap\mathbb{R}_{+}^{N}$ are $j(j+N-2)$, $j\geq1$. So $\lambda_{\Lambda}=N-1$ and
$\lambda_{\Lambda}^{+}=2N$ when $\Lambda=\Lambda_{\Sigma}$, and (\ref{1.12})
becomes $(\alpha-2)^{2}\leq N+1$. For simplicity, we only state the case
$\alpha=0$.

\begin{corollary}
\label{C4}Let $u\in C_{0}^{2}(\mathbb{R}_{+}^{N})$, that is, $u\in
C^{2}(\overline{\mathbb{R}_{+}^{N}}\setminus\{0\})$, $u=0$ on $\partial
\mathbb{R}_{+}^{N}$, and $u=0$ in neighborhoods of $0$ and $\infty$. If
$N\geq3$, then%
\begin{align*}
\int_{\mathbb{R}_{+}^{N}}|\Delta u|^{2}dx  &  \geq\frac{N^{2}+4}{2}%
\int_{\mathbb{R}_{+}^{N}}\frac{|\nabla u|^{2}}{|x|^{2}}dx-\frac{N^{4}%
-8N^{3}+40N^{2}-32N+80}{16}\int_{\mathbb{R}_{+}^{N}}\frac{|u|^{2}}{|x|^{4}%
}dx\\
&  \geq\frac{(N^{2}-4)^{2}}{4(N^{2}-4N+12)}\int_{\mathbb{R}_{+}^{N}}%
\frac{|\nabla u|^{2}}{|x|^{2}}dx.
\end{align*}
If $N=2$, then%
\[
\int_{\mathbb{R}_{+}^{2}}|\Delta u|^{2}dx\geq3\int_{\mathbb{R}_{+}^{2}}%
\frac{|\nabla u|^{2}}{|x|^{2}}dx-6\int_{\mathbb{R}_{+}^{2}}\frac{|u|^{2}%
}{|x|^{4}}dx\geq0.
\]
In both cases, the constant of the first order term is optimal in the sense of
Theorem \ref{T2}, and the constant of the zero order term is determined by it.
\end{corollary}

The constant $\frac{(N^{2}-4)^{2}}{4(N^{2}-4N+12)}$ is the optimal
Hardy-Rellich constant on the half-space in \cite{BC25}. We note that these
inequalities are different from the geometric inequalities in \cite{DDD, DLP21}, where the weights are powers of the distance $x_{N}$ to the boundary.

\medskip

Our results also apply to partially antisymmetric functions. Let $2\leq
m\leq N$. As in \cite{JTFY}, a function $u:\mathbb{R}^{N}\rightarrow
\mathbb{R}$ is called $m$-antisymmetric if%
\[
u(\ldots,x_{i},\ldots,x_{j},\ldots)=-u(\ldots,x_{j},\ldots,x_{i},\ldots
)\quad\text{for all }1\leq i<j\leq m.
\]
When $m=N$, these are the antisymmetric functions of \cite{FHLS24, HOL21}.
By \cite{JTFY}, an $m$-antisymmetric function has no spherical harmonics of
degree less than $\frac{m(m-1)}{2}$. For a positive integer $k$, let, as in
\cite[Remark 2.4]{BC25},%
\[
\Lambda_{k}=\{j(j+N-2):j\geq k\},\qquad\text{so that }\lambda_{\Lambda_{k}%
}=k(k+N-2).
\]
Then all our inequalities apply to $m$-antisymmetric functions in $C_{c}%
^{2}(\mathbb{R}^{N}\setminus\{0\})$, with $\Lambda=\Lambda_{k}$ and
$k=\frac{m(m-1)}{2}$. For simplicity we only state the case $\alpha=0$. We
set%
\begin{equation}
n=N-2+m(m-1). \label{1.17}%
\end{equation}

\begin{corollary}
\label{C5}Let $N\geq3$, $2\leq m\leq N$, and let $n$ be given by (\ref{1.17}).
Let $u\in C_{c}^{2}(\mathbb{R}^{N}\setminus\{0\})$ be $m$-antisymmetric.

\begin{enumerate}
\item[(a)] For $s\in\mathbb{R}$, the inequality%
\[
\int_{\mathbb{R}^{N}}|\Delta u|^{2}dx\geq-s\int_{\mathbb{R}^{N}}%
\frac{|\nabla u|^{2}}{|x|^{2}}dx+\left[  \frac{(n^{2}-4)^{2}}{16}%
+\frac{n^{2}-4N+12}{4}s\right]  \int_{\mathbb{R}^{N}}\frac{|u|^{2}}{|x|^{4}%
}dx
\]
holds for all such $u$ if and only if $s\geq-\frac{n^{2}+4}{2}$.

\item[(b)] We have%
\begin{align*}
\int_{\mathbb{R}^{N}}|\Delta u|^{2}dx  &  \geq\frac{n^{2}+4}{2}\int
_{\mathbb{R}^{N}}\frac{|\nabla u|^{2}}{|x|^{2}}dx-\frac{2(n^{2}%
+4)(n^{2}-4N+12)-(n^{2}-4)^{2}}{16}\int_{\mathbb{R}^{N}}\frac{|u|^{2}}%
{|x|^{4}}dx\\
&  \geq\frac{(n^{2}-4)^{2}}{4(n^{2}-4N+12)}\int_{\mathbb{R}^{N}}\frac{|\nabla
u|^{2}}{|x|^{2}}dx.
\end{align*}
The constant $\frac{n^{2}+4}{2}$ cannot be enlarged, no matter how large the
constant of the zero order term is, if we want both inequalities to hold.
Moreover, the constant of the zero order term is determined by the constant
of the first order term, in the sense of Theorem \ref{T2}(i).
\end{enumerate}
\end{corollary}

The constant $\frac{(n^{2}-4)^{2}}{4(n^{2}-4N+12)}$ is the sharp
Hardy-Rellich constant for $m$-antisymmetric functions obtained in
\cite{JTFY}. When $m=2$, we have $n=N$, and the constants in Corollary \ref{C5} are the
constants in Corollary \ref{C4}. Indeed, the $2$-antisymmetric functions are
the functions which are odd with respect to the hyperplane $\{x_{1}=x_{2}\}$,
and they correspond to the same set $\Lambda_{1}=\{j(j+N-2):j\geq1\}$ as the
functions on the half-space. We stress
that, in contrast with Corollary \ref{C2}(c), the improvement in Corollary
\ref{C5}(b) holds in every dimension $N\geq3$. The reason is that the gap
condition (\ref{1.12}) becomes $m(m-1)+N-1\geq4$, which is always true when
$N\geq3$.

Finally, we consider the radial derivative $\mathcal{R}$ and the radial
Laplacian $\mathcal{R}_{2}$. These operators were used in \cite{DLT19}, where
it was shown that the Hardy-Rellich identities with Bessel pairs hold for all
functions, and not only for radial functions. In this case, we do not need
any orthogonality condition, and we have an identity.

\begin{theorem}
\label{T3}Let $\alpha,s\in\mathbb{R}$. For all $u\in C_{0}^{2}(C_{\Sigma})$, we
have%
\begin{align}
\int_{C_{\Sigma}}|x|^{\alpha}|\mathcal{R}_{2}u|^{2}dx  &  =-s\int
_{C_{\Sigma}}|x|^{\alpha-2}|\mathcal{R}u|^{2}dx+\left(  \gamma_{\alpha}%
^{2}+\widehat{\gamma}_{\alpha}^{2}s\right)  \int_{C_{\Sigma}}|x|^{\alpha
-4}|u|^{2}dx\nonumber\\
&  +\int_{C_{\Sigma}}|x|^{\alpha}\left\vert \mathcal{R}_{2}u+(\alpha
-2)\frac{\mathcal{R}u}{|x|}+\widehat{\gamma}_{\alpha}^{2}\frac{u}{|x|^{2}%
}\right\vert ^{2}dx\label{1.18}\\
&  +\left(  2\overline{\gamma}_{\alpha}+s\right)  \int_{C_{\Sigma}%
}|x|^{\alpha-2}\left\vert \mathcal{R}u+\widehat{\gamma}_{\alpha}\frac{u}%
{|x|}\right\vert ^{2}dx.\nonumber
\end{align}
Moreover:

\begin{enumerate}
\item[(a)] Let $K\in\mathbb{R}$. The inequality%
\[
\int_{C_{\Sigma}}|x|^{\alpha}|\mathcal{R}_{2}u|^{2}dx\geq-s\int_{C_{\Sigma}%
}|x|^{\alpha-2}|\mathcal{R}u|^{2}dx+K\int_{C_{\Sigma}}|x|^{\alpha-4}%
|u|^{2}dx
\]
holds for all $u\in C_{0}^{2}(C_{\Sigma})$ if and only if%
\[
K\leq\gamma_{\alpha}^{2}+\widehat{\gamma}_{\alpha}^{2}s-\frac{1}{4}\left[
\left(  2\overline{\gamma}_{\alpha}+s\right)  _{-}\right]  ^{2}.
\]
In particular, it holds with $K=\gamma_{\alpha}^{2}+\widehat{\gamma}_{\alpha
}^{2}s$ if and only if $s\geq-2\overline{\gamma}_{\alpha}=-\frac
{(N-2)^{2}+(\alpha-2)^{2}}{2}$.

\item[(b)] Let $\alpha\neq4-N$. Then the optimal constant in the inequality%
\[
\int_{C_{\Sigma}}|x|^{\alpha}|\mathcal{R}_{2}u|^{2}dx\geq C\int_{C_{\Sigma}%
}|x|^{\alpha-2}|\mathcal{R}u|^{2}dx,\qquad u\in C_{0}^{2}(C_{\Sigma}),
\]
is $C=\frac{(N-\alpha)^{2}}{4}$. Moreover, the inequalities%
\begin{align*}
\int_{C_{\Sigma}}|x|^{\alpha}|\mathcal{R}_{2}u|^{2}dx  &  \geq A\int
_{C_{\Sigma}}|x|^{\alpha-2}|\mathcal{R}u|^{2}dx-B\int_{C_{\Sigma}}%
|x|^{\alpha-4}|u|^{2}dx\\
&  \geq\frac{(N-\alpha)^{2}}{4}\int_{C_{\Sigma}}|x|^{\alpha-2}|\mathcal{R}%
u|^{2}dx
\end{align*}
hold for all $u\in C_{0}^{2}(C_{\Sigma})$ if and only if%
\[
\frac{(N-\alpha)^{2}}{4}\leq A\leq\frac{(N-2)^{2}+(\alpha-2)^{2}}{2}%
\quad\text{and}\quad B=\left(  A-\frac{(N-\alpha)^{2}}{4}\right)  \left(
\frac{N+\alpha-4}{2}\right)  ^{2}.
\]
\end{enumerate}
\end{theorem}

When $\alpha=0$ and $s=-\frac{N^{2}-4N+8}{2}$, the last term in (\ref{1.18})
is zero, and we get the identity in the proof of \cite[Theorem 1.1]{DDD}:%
\begin{align*}
&  \int|\mathcal{R}_{2}u|^{2}dx-\frac{N^{2}-4N+8}{2}\int\frac{|\mathcal{R}%
u|^{2}}{|x|^{2}}dx+\frac{(N-4)^{4}}{16}\int\frac{|u|^{2}}{|x|^{4}}dx\\
&  =\int\left\vert \mathcal{R}_{2}u-2\frac{\mathcal{R}u}{|x|}+\frac
{(N-4)^{2}}{4}\frac{u}{|x|^{2}}\right\vert ^{2}dx.
\end{align*}
The identity (\ref{1.18}) holds on every cone, and there is no condition on the
dimension or on $\alpha$. This is different from Theorem \ref{T2}. In Theorem
\ref{T2}, the condition (\ref{1.16}) decides whether we can pass from
$\mathcal{R}_{2}$, $\mathcal{R}$ to $\Delta$, $\nabla$.

\medskip

The paper is organized as follows. In Section \ref{S2}, we recall the
Emden-Fowler transform and we reduce all the inequalities to one-dimensional
problems. We prove Theorem \ref{T1} and Corollaries \ref{C1} and \ref{C0} in
Section \ref{S3}. Section \ref{S4} is devoted to the proofs of Theorem
\ref{T2} and of Corollaries \ref{C2}--\ref{C4}. We prove Theorem \ref{T3} in
Section \ref{S5}. Finally, in Section \ref{S6}, we prove
Corollary \ref{C5}, and we give some comments on the Dirichlet case, on
the case $s<-A_{\alpha}(\Sigma;\Lambda)$ and on the case of one eigenvalue.

\section{The Emden-Fowler transform and one-dimensional problems}\label{S2}

\subsection{The Emden-Fowler transform}

Let $Z_{\Sigma}=\mathbb{R}\times\Sigma$. As in \cite{BC25, CM12}, for $u\in
C_{0}^{2}(C_{\Sigma})$ we define $w=T(u):\overline{Z_{\Sigma}}\rightarrow
\mathbb{R}$ by%
\begin{equation}
u(x)=|x|^{\frac{4-N-\alpha}{2}}w\left(  -\log|x|,\frac{x}{|x|}\right)  .
\label{2.1}%
\end{equation}
Note that $\frac{4-N-\alpha}{2}=-\widehat{\gamma}_{\alpha}$. Then $w\in
C^{2}(\overline{Z_{\Sigma}})$, $w=0$ on $\mathbb{R}\times\partial\Sigma$, and
$w=0$ when $|t|$ is large. As in \cite{BC25}, we set%
\begin{equation}
y_{j}(t)=\int_{\Sigma}w(t,\sigma)\varphi_{j}(\sigma)d\sigma,\qquad j\geq1.
\label{2.2}%
\end{equation}
Then $y_{j}\in C_{c}^{2}(\mathbb{R})$ and $y_{j}^{(k)}(t)=\int_{\Sigma}%
\partial_{t}^{k}w(t,\sigma)\varphi_{j}(\sigma)d\sigma$ for $k=1,2$. If $u\in
C_{0}^{2}(C_{\Sigma};\Lambda)$, then $y_{j}=0$ for all $j\notin I_{\Lambda}$.

\begin{lemma}
\label{L1}Let $\alpha\in\mathbb{R}$ and $u\in C_{0}^{2}(C_{\Sigma})$. Then%
\begin{align}
\int_{C_{\Sigma}}|x|^{\alpha-4}|u|^{2}dx  &  =\sum_{j}\int_{\mathbb{R}}%
|y_{j}|^{2}dt,\label{2.3}\\
\int_{C_{\Sigma}}|x|^{\alpha-2}|\nabla u|^{2}dx  &  =\sum_{j}\int_{\mathbb{R}%
}\left[  |y_{j}^{\prime}|^{2}+\left(  \lambda_{j}+\widehat{\gamma}_{\alpha
}^{2}\right)  |y_{j}|^{2}\right]  dt,\label{2.4}\\
\int_{C_{\Sigma}}|x|^{\alpha}|\Delta u|^{2}dx  &  =\sum_{j}\int_{\mathbb{R}%
}\left[  |y_{j}^{\prime\prime}|^{2}+2\left(  \lambda_{j}+\overline{\gamma
}_{\alpha}\right)  |y_{j}^{\prime}|^{2}+\left(  \lambda_{j}+\gamma_{\alpha
}\right)  ^{2}|y_{j}|^{2}\right]  dt,\label{2.5}\\
\int_{C_{\Sigma}}|x|^{\alpha-2}|\mathcal{R}u|^{2}dx  &  =\sum_{j}%
\int_{\mathbb{R}}\left[  |y_{j}^{\prime}|^{2}+\widehat{\gamma}_{\alpha}%
^{2}|y_{j}|^{2}\right]  dt,\label{2.6}\\
\int_{C_{\Sigma}}|x|^{\alpha}|\mathcal{R}_{2}u|^{2}dx  &  =\sum_{j}%
\int_{\mathbb{R}}\left[  |y_{j}^{\prime\prime}|^{2}+2\overline{\gamma}%
_{\alpha}|y_{j}^{\prime}|^{2}+\gamma_{\alpha}^{2}|y_{j}|^{2}\right]
dt,\label{2.7}%
\end{align}
and%
\begin{align}
\int_{C_{\Sigma}}|x|^{\alpha}\left\vert \mathcal{R}_{2}u+(\alpha
-2)\frac{\mathcal{R}u}{|x|}+\widehat{\gamma}_{\alpha}^{2}\frac{u}{|x|^{2}%
}\right\vert ^{2}dx  &  =\sum_{j}\int_{\mathbb{R}}|y_{j}^{\prime\prime}%
|^{2}dt,\label{2.8}\\
\int_{C_{\Sigma}}|x|^{\alpha-2}\left\vert \mathcal{R}u+\widehat{\gamma
}_{\alpha}\frac{u}{|x|}\right\vert ^{2}dx  &  =\sum_{j}\int_{\mathbb{R}%
}|y_{j}^{\prime}|^{2}dt. \label{2.9}%
\end{align}
\end{lemma}

The identities (\ref{2.3})--(\ref{2.5}) are essentially \cite[Lemma
2.3]{BC25} (see also \cite[Lemma 3.4]{CM12}). For completeness, we give a
short proof, which also gives (\ref{2.6})--(\ref{2.9}).

\begin{proof}
Let $r=|x|$, $\sigma=x/|x|$ and $t=-\log r$. To simplify the computations, we
write $a=\frac{N-2}{2}$ and $b=\frac{\alpha-2}{2}$. Then $\gamma_{\alpha
}=a^{2}-b^{2}$, $\overline{\gamma}_{\alpha}=a^{2}+b^{2}$ and $\widehat{\gamma
}_{\alpha}=a+b$. Since $r\partial_{r}=-\partial_{t}$, direct computations give%
\begin{align}
r\mathcal{R}u  &  =-r^{-\widehat{\gamma}_{\alpha}}\left(  w_{t}%
+\widehat{\gamma}_{\alpha}w\right)  ,\label{2.10}\\
r^{2}\partial_{r}^{2}u  &  =r^{-\widehat{\gamma}_{\alpha}}\left(
w_{tt}+(2\widehat{\gamma}_{\alpha}+1)w_{t}+(\widehat{\gamma}_{\alpha}%
^{2}+\widehat{\gamma}_{\alpha})w\right)  .\nonumber
\end{align}
Since $2\widehat{\gamma}_{\alpha}+2-N=\alpha-2=2b$ and $\widehat{\gamma
}_{\alpha}(\widehat{\gamma}_{\alpha}+2-N)=(a+b)(b-a)=-\gamma_{\alpha}$, we get%
\begin{equation}
r^{2}\mathcal{R}_{2}u=r^{2}\partial_{r}^{2}u+(N-1)r\partial_{r}%
u=r^{-\widehat{\gamma}_{\alpha}}\left(  w_{tt}+2bw_{t}-\gamma_{\alpha}w\right)
. \label{2.11}%
\end{equation}
Since $\Delta=\mathcal{R}_{2}+r^{-2}\Delta_{\sigma}$, we also get%
\begin{equation}
r^{2}\Delta u=r^{-\widehat{\gamma}_{\alpha}}\left(  w_{tt}+2bw_{t}%
-\gamma_{\alpha}w+\Delta_{\sigma}w\right)  . \label{2.12}%
\end{equation}
Moreover, $\widehat{\gamma}_{\alpha}^{2}-2b\widehat{\gamma}_{\alpha}%
-\gamma_{\alpha}=(a+b)^{2}-2b(a+b)-a^{2}+b^{2}=0$. Hence, by (\ref{2.10}) and
(\ref{2.11}),%
\begin{equation}
r^{2}\left(  \mathcal{R}_{2}u+2b\frac{\mathcal{R}u}{r}+\widehat{\gamma
}_{\alpha}^{2}\frac{u}{r^{2}}\right)  =r^{-\widehat{\gamma}_{\alpha}}%
w_{tt},\qquad r\left(  \mathcal{R}u+\widehat{\gamma}_{\alpha}\frac{u}%
{r}\right)  =-r^{-\widehat{\gamma}_{\alpha}}w_{t}. \label{2.13}%
\end{equation}
Since $dx=r^{N-1}drd\sigma=r^{N}dtd\sigma$ and $\alpha-4-2\widehat{\gamma
}_{\alpha}+N=0$, we have, for every continuous function $F$ of $(t,\sigma)$,%
\[
\int_{C_{\Sigma}}|x|^{\alpha-4}\left\vert r^{-\widehat{\gamma}_{\alpha}%
}F\right\vert ^{2}dx=\int_{\mathbb{R}}\int_{\Sigma}|F|^{2}d\sigma dt.
\]
Now we expand all the functions in the basis $\{\varphi_{j}\}$. For a fixed
$t$, the coefficients of $w(t,\cdot)$, $w_{t}(t,\cdot)$ and $w_{tt}(t,\cdot)$
are $y_{j}(t)$, $y_{j}^{\prime}(t)$ and $y_{j}^{\prime\prime}(t)$. Since
$w(t,\cdot)$ and $\varphi_{j}$ are in $C^{2}(\overline{\Sigma})$ and vanish on
$\partial\Sigma$, Green's formula gives $\int_{\Sigma}\Delta_{\sigma
}w(t,\cdot)\varphi_{j}d\sigma=-\lambda_{j}y_{j}(t)$. Also, since
$w(t,\cdot)\in H_{0}^{1}(\Sigma)$, we have $\int_{\Sigma}|\nabla_{\sigma
}w(t,\cdot)|^{2}d\sigma=\sum_{j}\lambda_{j}|y_{j}(t)|^{2}$, where
$\nabla_{\sigma}$ is the gradient on $\mathbb{S}^{N-1}$. Therefore, by
Parseval's identity and (\ref{2.10})--(\ref{2.13}), and since $r^{2}|\nabla
u|^{2}=|r\mathcal{R}u|^{2}+|\nabla_{\sigma}u|^{2}$, we obtain%
\begin{align*}
\int_{C_{\Sigma}}|x|^{\alpha-2}|\nabla u|^{2}dx  &  =\sum_{j}\int_{\mathbb{R}%
}\left[  |y_{j}^{\prime}+\widehat{\gamma}_{\alpha}y_{j}|^{2}+\lambda_{j}%
|y_{j}|^{2}\right]  dt,\\
\int_{C_{\Sigma}}|x|^{\alpha}|\Delta u|^{2}dx  &  =\sum_{j}\int_{\mathbb{R}%
}\left\vert y_{j}^{\prime\prime}+2by_{j}^{\prime}-(\lambda_{j}+\gamma_{\alpha
})y_{j}\right\vert ^{2}dt,\\
\int_{C_{\Sigma}}|x|^{\alpha-2}|\mathcal{R}u|^{2}dx  &  =\sum_{j}%
\int_{\mathbb{R}}|y_{j}^{\prime}+\widehat{\gamma}_{\alpha}y_{j}|^{2}dt,\\
\int_{C_{\Sigma}}|x|^{\alpha}|\mathcal{R}_{2}u|^{2}dx  &  =\sum_{j}%
\int_{\mathbb{R}}\left\vert y_{j}^{\prime\prime}+2by_{j}^{\prime}%
-\gamma_{\alpha}y_{j}\right\vert ^{2}dt,
\end{align*}
together with (\ref{2.3}), (\ref{2.8}) and (\ref{2.9}). Finally, for $y\in
C_{c}^{2}(\mathbb{R})$ we have $\int yy^{\prime}dt=\int y^{\prime}%
y^{\prime\prime}dt=0$ and $\int yy^{\prime\prime}dt=-\int|y^{\prime}|^{2}dt$.
Therefore $\int|y^{\prime}+\widehat{\gamma}_{\alpha}y|^{2}dt=\int\left(
|y^{\prime}|^{2}+\widehat{\gamma}_{\alpha}^{2}|y|^{2}\right)  dt$ and, for
$c\in\mathbb{R}$,%
\[
\int_{\mathbb{R}}\left\vert y^{\prime\prime}+2by^{\prime}-cy\right\vert
^{2}dt=\int_{\mathbb{R}}\left[  |y^{\prime\prime}|^{2}+(4b^{2}+2c)|y^{\prime
}|^{2}+c^{2}|y|^{2}\right]  dt.
\]
Since $4b^{2}+2(\lambda+\gamma_{\alpha})=2(\lambda+\overline{\gamma}_{\alpha
})$, we obtain (\ref{2.4})--(\ref{2.7}).
\end{proof}

\subsection{One-dimensional problems}

For $A,B\in\mathbb{R}$ and $\lambda\geq0$, we define the polynomial%
\begin{equation}
q_{\lambda}(X)=X^{2}+\left(  2\lambda+2\overline{\gamma}_{\alpha}-A\right)
X+\left(  \lambda+\gamma_{\alpha}\right)  ^{2}-A\left(  \lambda
+\widehat{\gamma}_{\alpha}^{2}\right)  +B. \label{2.14}%
\end{equation}
By Lemma \ref{L1}, for all $u\in C_{0}^{2}(C_{\Sigma};\Lambda)$,%
\begin{align}
&  \int_{C_{\Sigma}}|x|^{\alpha}|\Delta u|^{2}dx-A\int_{C_{\Sigma}}%
|x|^{\alpha-2}|\nabla u|^{2}dx+B\int_{C_{\Sigma}}|x|^{\alpha-4}|u|^{2}%
dx\label{2.15}\\
&  =\sum_{j\in I_{\Lambda}}\int_{\mathbb{R}}\left[  |y_{j}^{\prime\prime}%
|^{2}+\left(  2\lambda_{j}+2\overline{\gamma}_{\alpha}-A\right)
|y_{j}^{\prime}|^{2}+\left(  \left(  \lambda_{j}+\gamma_{\alpha}\right)
^{2}-A\left(  \lambda_{j}+\widehat{\gamma}_{\alpha}^{2}\right)  +B\right)
|y_{j}|^{2}\right]  dt.\nonumber
\end{align}
Note that the coefficients of the $j$-th term on the right hand side of
(\ref{2.15}) are the coefficients of $q_{\lambda_{j}}$. The series converges
absolutely, since all the series in Lemma \ref{L1} converge.

We will use the following test functions, as in \cite{DDD}.

\begin{lemma}
\label{L2}Let $\chi\in C_{0}^{\infty}(\mathbb{R})$ such that $0\leq\chi\leq1$,
$\chi=1$ on $[-1,1]$ and $\operatorname{supp}\chi\subset\lbrack-2,2]$. For
$\tau\geq0$ and $R\geq1$, let $y_{R}(t)=\chi(t/R)\cos(\tau t)$ and
$M_{R}=\int_{\mathbb{R}}|y_{R}|^{2}dt$. Then $M_{R}\rightarrow\infty$ as
$R\rightarrow\infty$, and%
\[
\int_{\mathbb{R}}|y_{R}^{\prime}|^{2}dt=\tau^{2}M_{R}+O(1),\qquad
\int_{\mathbb{R}}|y_{R}^{\prime\prime}|^{2}dt=\tau^{4}M_{R}+O(1)\qquad\text{as
}R\rightarrow\infty.
\]
\end{lemma}

\begin{proof}
Let $\chi_{R}(t)=\chi(t/R)$. If $\tau=0$, then $M_{R}\geq2R$ and $\int
|y_{R}^{(k)}|^{2}dt=R^{1-2k}\int|\chi^{(k)}|^{2}dt=O(1)$ for $k=1,2$. Let
$\tau>0$. Then $M_{R}\geq\int_{-R}^{R}\cos^{2}(\tau t)dt\geq R-\frac{1}{2\tau
}$. For $k\geq1$, we have $\chi_{R}^{(k)}=O(R^{-k})$, and $\chi_{R}^{(k)}$ is
supported in a set of measure $2R$. So, in the expansions of $|y_{R}^{\prime
}|^{2}$ and $|y_{R}^{\prime\prime}|^{2}$, each term containing a derivative of
$\chi_{R}$ gives $O(1)$. Therefore%
\[
\int|y_{R}^{\prime}|^{2}dt=\tau^{2}\int\chi_{R}^{2}\sin^{2}(\tau
t)dt+O(1),\qquad\int|y_{R}^{\prime\prime}|^{2}dt=\tau^{4}M_{R}+O(1).
\]
Finally, by integration by parts,%
\[
\int\chi_{R}^{2}\left(  \sin^{2}(\tau t)-\cos^{2}(\tau t)\right)
dt=-\int\chi_{R}^{2}\cos(2\tau t)dt=\frac{1}{2\tau}\int\left(  \chi_{R}%
^{2}\right)  ^{\prime}\sin(2\tau t)dt=O(1),
\]
since $\int|(\chi_{R}^{2})^{\prime}|dt=\int|(\chi^{2})^{\prime}|dt$.
\end{proof}

\begin{proposition}
\label{P1}Let $\alpha,A,B\in\mathbb{R}$ and let $\Lambda$ be a nonempty subset
of $\Lambda_{\Sigma}$. Then%
\begin{equation}
\int_{C_{\Sigma}}|x|^{\alpha}|\Delta u|^{2}dx\geq A\int_{C_{\Sigma}%
}|x|^{\alpha-2}|\nabla u|^{2}dx-B\int_{C_{\Sigma}}|x|^{\alpha-4}%
|u|^{2}dx\label{2.16}%
\end{equation}
holds for all $u\in C_{0}^{2}(C_{\Sigma};\Lambda)$ if and only if the
polynomial $q_{\lambda}$ in (\ref{2.14}) satisfies $q_{\lambda}(X)\geq0$ for
all $X\geq0$ and all $\lambda\in\Lambda$.
\end{proposition}

\begin{proof}
Assume that $q_{\lambda}(X)\geq0$ for all $X\geq0$ and all $\lambda\in\Lambda
$. For $y\in C_{c}^{2}(\mathbb{R})$ and $\lambda\in\Lambda$, by Plancherel's
theorem, with $\widehat{y}(\xi)=\int_{\mathbb{R}}y(t)e^{-i\xi t}dt$,%
\begin{align*}
&  \int_{\mathbb{R}}\left[  |y^{\prime\prime}|^{2}+\left(  2\lambda
+2\overline{\gamma}_{\alpha}-A\right)  |y^{\prime}|^{2}+\left(  \left(
\lambda+\gamma_{\alpha}\right)  ^{2}-A\left(  \lambda+\widehat{\gamma}%
_{\alpha}^{2}\right)  +B\right)  |y|^{2}\right]  dt\\
&  =\frac{1}{2\pi}\int_{\mathbb{R}}q_{\lambda}(\xi^{2})|\widehat{y}(\xi
)|^{2}d\xi\geq0.
\end{align*}
Hence (\ref{2.16}) follows from (\ref{2.15}).

Conversely, assume that (\ref{2.16}) holds for all $u\in C_{0}^{2}(C_{\Sigma
};\Lambda)$. Let $\lambda\in\Lambda$ and $\tau\geq0$. Let $j_{0}\in I_{\Lambda}$ be such
that $\lambda_{j_{0}}=\lambda$. Let $y_{R}$ and
$M_{R}$ be as in Lemma \ref{L2}, and let%
\[
u_{R}(x)=|x|^{-\widehat{\gamma}_{\alpha}}y_{R}\left(  -\log|x|\right)
\varphi_{j_{0}}\left(  \frac{x}{|x|}\right)  .
\]
Then $u_{R}\in C^{2}(\overline{C_{\Sigma}}\setminus\{0\})$, $u_{R}=0$ on
$\partial C_{\Sigma}$, and $u_{R}=0$ in neighborhoods of $0$ and $\infty$.
Moreover, the only nonzero coefficient of $u_{R}$ is $y_{j_{0}}=y_{R}$. Hence
$u_{R}\in C_{0}^{2}(C_{\Sigma};\Lambda)$. By (\ref{2.15}) and Lemma \ref{L2},%
\begin{align*}
0  &  \leq\int_{C_{\Sigma}}|x|^{\alpha}|\Delta u_{R}|^{2}dx-A\int_{C_{\Sigma
}}|x|^{\alpha-2}|\nabla u_{R}|^{2}dx+B\int_{C_{\Sigma}}|x|^{\alpha-4}%
|u_{R}|^{2}dx\\
&  =q_{\lambda}(\tau^{2})M_{R}+O(1).
\end{align*}
Dividing by $M_{R}$ and letting $R\rightarrow\infty$, we get $q_{\lambda}%
(\tau^{2})\geq0$.
\end{proof}

The same argument works for first order inequalities. By (\ref{2.3}) and
(\ref{2.4}), for $C,D\in\mathbb{R}$,%
\begin{align*}
&  C\int_{C_{\Sigma}}|x|^{\alpha-2}|\nabla u|^{2}dx-D\int_{C_{\Sigma}%
}|x|^{\alpha-4}|u|^{2}dx\\
&  =\sum_{j\in I_{\Lambda}}\int_{\mathbb{R}}\left[  C|y_{j}^{\prime}%
|^{2}+\left(  C(\lambda_{j}+\widehat{\gamma}_{\alpha}^{2})-D\right)
|y_{j}|^{2}\right]  dt.
\end{align*}
If $C\geq0$ and $D\leq C(\lambda_{\Lambda}+\widehat{\gamma}_{\alpha}^{2})$,
then every term on the right hand side is nonnegative, since $\lambda_{j}%
\geq\lambda_{\Lambda}$. Conversely, testing with the functions $u_{R}$ in the
proof of Proposition \ref{P1} and using Lemma \ref{L2}, we get $C\tau
^{2}+C(\lambda+\widehat{\gamma}_{\alpha}^{2})-D\geq0$ for all $\tau\geq0$ and
$\lambda\in\Lambda$. Letting $\tau\rightarrow\infty$ gives $C\geq0$, and
taking $\tau=0$ and $\lambda=\lambda_{\Lambda}$ gives $D\leq C(\lambda
_{\Lambda}+\widehat{\gamma}_{\alpha}^{2})$. So we get the following lemma. It
contains the sharp weighted Hardy inequality on cones.

\begin{lemma}
\label{L3}Let $\alpha,C,D\in\mathbb{R}$ and let $\Lambda$ be a nonempty subset
of $\Lambda_{\Sigma}$. Then%
\[
C\int_{C_{\Sigma}}|x|^{\alpha-2}|\nabla u|^{2}dx\geq D\int_{C_{\Sigma}%
}|x|^{\alpha-4}|u|^{2}dx
\]
holds for all $u\in C_{0}^{2}(C_{\Sigma};\Lambda)$ if and only if $C\geq0$ and
$D\leq C(\lambda_{\Lambda}+\widehat{\gamma}_{\alpha}^{2})$.
\end{lemma}

We also need two algebraic identities. They can be checked by
expanding both sides with $\gamma_{\alpha}=a^{2}-b^{2}$, $\overline{\gamma
}_{\alpha}=a^{2}+b^{2}$ and $\widehat{\gamma}_{\alpha}=a+b$, where
$a=\frac{N-2}{2}$ and $b=\frac{\alpha-2}{2}$.

\begin{lemma}
\label{L4}For all $\lambda\in\mathbb{R}$,%
\begin{align}
\left(  \lambda+\gamma_{\alpha}\right)  ^{2}  &  =\left(  \lambda
+\widehat{\gamma}_{\alpha}^{2}\right)  ^{2}-(N-2)(\alpha-2)\left(
\lambda+\widehat{\gamma}_{\alpha}^{2}\right)  -(\alpha-2)^{2}\lambda
,\label{2.17}\\
2\left(  \lambda+\overline{\gamma}_{\alpha}\right)  \left(  \lambda
+\widehat{\gamma}_{\alpha}^{2}\right)  -\left(  \lambda+\gamma_{\alpha
}\right)  ^{2}  &  =p_{\alpha}(\lambda). \label{2.18}%
\end{align}
\end{lemma}

The next lemma is \cite[Theorem 2.1]{BC25} in the case $\lambda_{\Lambda
}+\widehat{\gamma}_{\alpha}^{2}>0$. We give a short proof by using
Proposition \ref{P1}.

\begin{lemma}
\label{L5}Let $\alpha\in\mathbb{R}$ and let $\Lambda$ be a nonempty subset of
$\Lambda_{\Sigma}$ such that
$\lambda_{\Lambda}+\widehat{\gamma}_{\alpha}^{2}>0$. Then%
\[
\int_{C_{\Sigma}}|x|^{\alpha}|\Delta u|^{2}dx\geq A\int_{C_{\Sigma}%
}|x|^{\alpha-2}|\nabla u|^{2}dx
\]
holds for all $u\in C_{0}^{2}(C_{\Sigma};\Lambda)$ if and only if $A\leq
\mu_{\alpha}(\Sigma;\Lambda)$.
\end{lemma}

\begin{proof}
By Proposition \ref{P1} with $B=0$, the inequality holds if and only if, for
all $X\geq0$ and $\lambda\in\Lambda$,%
\[
X^{2}+\left(  2\lambda+2\overline{\gamma}_{\alpha}-A\right)  X+\left(
\lambda+\widehat{\gamma}_{\alpha}^{2}\right)  \left(  \frac{(\lambda
+\gamma_{\alpha})^{2}}{\lambda+\widehat{\gamma}_{\alpha}^{2}}-A\right)
\geq0.
\]
Taking $X=0$, we see that $A\leq\mu_{\alpha}(\Sigma;\Lambda)$ is necessary.
Conversely, let $A\leq\mu_{\alpha}(\Sigma;\Lambda)$. Then the constant term is
nonnegative. Also, by (\ref{2.18}),%
\[
2\lambda+2\overline{\gamma}_{\alpha}-A\geq2\lambda+2\overline{\gamma}_{\alpha
}-\frac{(\lambda+\gamma_{\alpha})^{2}}{\lambda+\widehat{\gamma}_{\alpha}^{2}%
}=\frac{p_{\alpha}(\lambda)}{\lambda+\widehat{\gamma}_{\alpha}^{2}}\geq0,
\]
since the coefficients of $p_{\alpha}$ are nonnegative. So the polynomial is
nonnegative on $[0,\infty)$.
\end{proof}

\section{Proofs of Theorem \ref{T1} and Corollaries \ref{C1} and \ref{C0}}\label{S3}

\begin{proof}
[Proof of Theorem \ref{T1}]By Proposition \ref{P1} with $A=-s$ and $B=-K$,
(\ref{1.9}) holds for all $u\in C_{0}^{2}(C_{\Sigma};\Lambda)$ if and only if,
for all $\lambda\in\Lambda$ and $X\geq0$,%
\[
X^{2}+\left(  2\lambda+2\overline{\gamma}_{\alpha}+s\right)  X+\left(
\lambda+\gamma_{\alpha}\right)  ^{2}+\left(  \lambda+\widehat{\gamma}_{\alpha
}^{2}\right)  s-K\geq0.
\]
For $\beta,c\in\mathbb{R}$, the minimum of $X^{2}+\beta X+c$ on $[0,\infty)$
is $c-\frac{1}{4}(\beta_{-})^{2}$. Therefore (\ref{1.9}) holds if and only if
$K\leq k_{\lambda}(s)$ for all $\lambda\in\Lambda$.

Now we compare $k_{\lambda}(s)$ with $\left(  \lambda_{\Lambda}+\gamma
_{\alpha}\right)  ^{2}+\left(  \lambda_{\Lambda}+\widehat{\gamma}_{\alpha}%
^{2}\right)  s$. Let $\delta=\lambda-\lambda_{\Lambda}\geq0$. Since $(\lambda
+\gamma_{\alpha})^{2}-(\lambda_{\Lambda}+\gamma_{\alpha})^{2}=\delta
(\lambda+\lambda_{\Lambda}+2\gamma_{\alpha})$ and $2\lambda+2\overline{\gamma
}_{\alpha}+s=2\delta+2\lambda_{\Lambda}+2\overline{\gamma}_{\alpha}+s$, we
have%
\begin{align}
&  k_{\lambda}(s)-\left[  \left(  \lambda_{\Lambda}+\gamma_{\alpha}\right)
^{2}+\left(  \lambda_{\Lambda}+\widehat{\gamma}_{\alpha}^{2}\right)  s\right]
\label{3.1}\\
&  =\delta\left(  \lambda+\lambda_{\Lambda}+2\gamma_{\alpha}+s\right)
-\frac{1}{4}\left[  \left(  2\delta+2\lambda_{\Lambda}+2\overline{\gamma
}_{\alpha}+s\right)  _{-}\right]  ^{2}.\nonumber
\end{align}
Taking $\lambda=\lambda_{\Lambda}$, that is $\delta=0$, we get%
\[
k_{\lambda_{\Lambda}}(s)=\left(  \lambda_{\Lambda}+\gamma_{\alpha}\right)
^{2}+\left(  \lambda_{\Lambda}+\widehat{\gamma}_{\alpha}^{2}\right)
s-\frac{1}{4}\left[  \left(  2\lambda_{\Lambda}+2\overline{\gamma}_{\alpha
}+s\right)  _{-}\right]  ^{2}.
\]
This gives the inequality in the second part of Theorem \ref{T1}.

Assume that $s\geq-A_{\alpha}(\Sigma;\Lambda)$. Then $2\lambda_{\Lambda
}+2\overline{\gamma}_{\alpha}+s\geq0$. So $k_{\lambda_{\Lambda}}(s)=\left(
\lambda_{\Lambda}+\gamma_{\alpha}\right)  ^{2}+\left(  \lambda_{\Lambda
}+\widehat{\gamma}_{\alpha}^{2}\right)  s$. Let $\lambda\in\Lambda$ with
$\lambda>\lambda_{\Lambda}$. Then $\lambda\geq\lambda_{\Lambda}^{+}$. Hence
$\lambda+\lambda_{\Lambda}+2\gamma_{\alpha}+s\geq\lambda_{\Lambda}^{+}%
+\lambda_{\Lambda}+2\gamma_{\alpha}+s\geq0$ and $2\delta+2\lambda_{\Lambda
}+2\overline{\gamma}_{\alpha}+s\geq0$. By (\ref{3.1}), $k_{\lambda}(s)\geq
k_{\lambda_{\Lambda}}(s)$. Therefore the equality holds.

Assume that $s<-A_{\alpha}(\Sigma;\Lambda)$. If $s<-2(\lambda_{\Lambda
}+\overline{\gamma}_{\alpha})$, then $k_{\lambda_{\Lambda}}(s)<\left(
\lambda_{\Lambda}+\gamma_{\alpha}\right)  ^{2}+\left(  \lambda_{\Lambda
}+\widehat{\gamma}_{\alpha}^{2}\right)  s$. If $s\geq-2(\lambda_{\Lambda
}+\overline{\gamma}_{\alpha})$, then $s<-(\lambda_{\Lambda}+\lambda_{\Lambda
}^{+}+2\gamma_{\alpha})$. In particular $\lambda_{\Lambda}^{+}<\infty$, and
(\ref{3.1}) with $\lambda=\lambda_{\Lambda}^{+}$ gives%
\[
k_{\lambda_{\Lambda}^{+}}(s)-\left[  \left(  \lambda_{\Lambda}+\gamma_{\alpha
}\right)  ^{2}+\left(  \lambda_{\Lambda}+\widehat{\gamma}_{\alpha}%
^{2}\right)  s\right]  \leq\left(  \lambda_{\Lambda}^{+}-\lambda_{\Lambda
}\right)  \left(  \lambda_{\Lambda}^{+}+\lambda_{\Lambda}+2\gamma_{\alpha
}+s\right)  <0.
\]
In both cases, the inequality is strict.
\end{proof}

\begin{proof}
[Proof of Corollary \ref{C1}]The first part follows from Theorem \ref{T1}. We
prove the identity (\ref{1.11}). We use (\ref{2.15}) with $A=-s$ and%
\[
B=-\left[  \left(  \lambda_{\Lambda}+\gamma_{\alpha}\right)  ^{2}+\left(
\lambda_{\Lambda}+\widehat{\gamma}_{\alpha}^{2}\right)  s\right]  .
\]
Let $\delta_{j}=\lambda_{j}-\lambda_{\Lambda}$. Then the coefficient of
$|y_{j}^{\prime}|^{2}$ in (\ref{2.15}) is%
\[
2\lambda_{j}+2\overline{\gamma}_{\alpha}+s=\left(  2\lambda_{\Lambda
}+2\overline{\gamma}_{\alpha}+s\right)  +2\delta_{j},
\]
and the coefficient of $|y_{j}|^{2}$ is%
\[
\left(  \lambda_{j}+\gamma_{\alpha}\right)  ^{2}+\left(  \lambda
_{j}+\widehat{\gamma}_{\alpha}^{2}\right)  s+B=\delta_{j}\left(  \lambda
_{j}+\lambda_{\Lambda}+2\gamma_{\alpha}+s\right)  .
\]
Summing over $j\in I_{\Lambda}$ and using (\ref{2.8}) and (\ref{2.9}), we get
(\ref{1.11}). Let $s\geq-A_{\alpha}(\Sigma;\Lambda)$. Then $2\lambda_{\Lambda
}+2\overline{\gamma}_{\alpha}+s\geq0$. If $\delta_{j}>0$, then $\lambda
_{j}\geq\lambda_{\Lambda}^{+}$, and so $\lambda_{j}+\lambda_{\Lambda}%
+2\gamma_{\alpha}+s\geq0$. Therefore all the terms in (\ref{1.11}) are
nonnegative.
\end{proof}

\begin{proof}
[Proof of Corollary \ref{C0}]Write $\mu^{\prime}=\mu_{4-\alpha}(\Sigma
;\Lambda)$, $s=-\mu^{\prime}$ and $c=\left(  \frac{N-\alpha}{2}\right)  ^{2}$.
Since $\gamma_{4-\alpha}=\gamma_{\alpha}$, $\overline{\gamma}_{4-\alpha
}=\overline{\gamma}_{\alpha}$ and $\widehat{\gamma}_{4-\alpha}^{2}=c$,
(\ref{2.18}) with $\alpha$ replaced by $4-\alpha$, together with%
\[
p_{4-\alpha}(\lambda)=\lambda^{2}+\left[  (\alpha-2)^{2}+\frac{(N-\alpha)^{2}%
}{2}\right]  \lambda+\frac{(N-\alpha)^{4}}{16}\geq0\qquad\text{for }%
\lambda\geq0,
\]
gives, for all $\lambda\in\Lambda$,%
\[
2\lambda+2\overline{\gamma}_{\alpha}-\mu^{\prime}\geq2\lambda+2\overline
{\gamma}_{\alpha}-\frac{(\lambda+\gamma_{\alpha})^{2}}{\lambda+c}%
=\frac{p_{4-\alpha}(\lambda)}{\lambda+c}\geq0.
\]
Hence $\left(  2\lambda+2\overline{\gamma}_{\alpha}+s\right)  _{-}=0$ and, by
(\ref{1.8}), $k_{\lambda}(s)=(\lambda+\gamma_{\alpha})^{2}-(\lambda
+\widehat{\gamma}_{\alpha}^{2})\mu^{\prime}$. Since $c-\widehat{\gamma
}_{\alpha}^{2}=\frac{(N-\alpha)^{2}-(N+\alpha-4)^{2}}{4}=(N-2)(2-\alpha)$, we
get%
\[
k_{\lambda}(s)=(\lambda+c)\left(  \frac{(\lambda+\gamma_{\alpha})^{2}%
}{\lambda+c}-\mu^{\prime}\right)  +(N-2)(2-\alpha)\mu^{\prime}\geq
(N-2)(2-\alpha)\mu^{\prime},
\]
with equality when $\lambda$ attains the minimum defining $\mu^{\prime}$. So
$\min_{\lambda\in\Lambda}k_{\lambda}(s)=(N-2)(2-\alpha)\mu^{\prime}$, and the
first two statements follow from Theorem \ref{T1}.

Now let $C>\mu^{\prime}$, and let $\lambda^{\ast}\in\Lambda$ attain the
minimum defining $\mu^{\prime}$. By (\ref{1.8}),%
\[
k_{\lambda^{\ast}}(-C)\leq(\lambda^{\ast}+\gamma_{\alpha})^{2}-(\lambda^{\ast
}+\widehat{\gamma}_{\alpha}^{2})C=(\lambda^{\ast}+c)(\mu^{\prime
}-C)+(N-2)(2-\alpha)C<(N-2)(2-\alpha)C.
\]
By Theorem \ref{T1} with $s=-C$, the inequality with $\mu^{\prime}$ replaced
by $C$ does not hold.
\end{proof}

\section{Proofs of Theorem \ref{T2} and Corollaries \ref{C2}--\ref{C4}}\label{S4}

We first study the condition (\ref{1.16}).

\begin{lemma}
\label{L6}Let $\alpha\in\mathbb{R}$ and let $\Lambda$ be a nonempty subset of
$\Lambda_{\Sigma}$ such that
$\lambda_{\Lambda}+\widehat{\gamma}_{\alpha}^{2}>0$. Then:

\begin{enumerate}
\item[(a)] For all $\lambda\in\Lambda$,%
\begin{equation}
\frac{(\lambda+\gamma_{\alpha})^{2}}{\lambda+\widehat{\gamma}_{\alpha}^{2}%
}-\frac{(\lambda_{\Lambda}+\gamma_{\alpha})^{2}}{\lambda_{\Lambda
}+\widehat{\gamma}_{\alpha}^{2}}=\left(  \lambda-\lambda_{\Lambda}\right)
\left[  1-\frac{(\alpha-2)^{2}\widehat{\gamma}_{\alpha}^{2}}{\left(
\lambda+\widehat{\gamma}_{\alpha}^{2}\right)  \left(  \lambda_{\Lambda
}+\widehat{\gamma}_{\alpha}^{2}\right)  }\right]  . \label{4.1}%
\end{equation}

\item[(b)] The minimum in (\ref{1.13}) is attained only at $\lambda
=\lambda_{\Lambda}$ if and only if (\ref{1.16}) holds.

\item[(c)] If (\ref{1.12}) holds, then (\ref{1.16}) holds.

\item[(d)] $A_{\alpha}(\Sigma;\Lambda)=2(\lambda_{\Lambda}+\overline{\gamma
}_{\alpha})$ if and only if (\ref{1.12}) holds.
\end{enumerate}
\end{lemma}

\begin{proof}
(a) For $\lambda\in\Lambda$, we have $\lambda+\widehat{\gamma}_{\alpha}%
^{2}\geq\lambda_{\Lambda}+\widehat{\gamma}_{\alpha}^{2}>0$. By (\ref{2.17}),%
\[
\frac{(\lambda+\gamma_{\alpha})^{2}}{\lambda+\widehat{\gamma}_{\alpha}^{2}%
}=\lambda+\widehat{\gamma}_{\alpha}^{2}-(N-2)(\alpha-2)-(\alpha-2)^{2}%
\frac{\lambda}{\lambda+\widehat{\gamma}_{\alpha}^{2}}.
\]
Then (\ref{4.1}) follows from the identity $\frac{\lambda}{\lambda+c}%
-\frac{\lambda_{\Lambda}}{\lambda_{\Lambda}+c}=\frac{c(\lambda-\lambda
_{\Lambda})}{(\lambda+c)(\lambda_{\Lambda}+c)}$ with $c=\widehat{\gamma
}_{\alpha}^{2}$.

(b) The bracket in (\ref{4.1}) is nondecreasing in $\lambda$. Hence the right
hand side of (\ref{4.1}) is positive for all $\lambda\in\Lambda\setminus
\{\lambda_{\Lambda}\}$ if and only if the bracket is positive at
$\lambda=\lambda_{\Lambda}^{+}$. This is (\ref{1.16}).

In (c) and (d), we may assume that $\lambda_{\Lambda}^{+}<+\infty$, since
otherwise (\ref{1.12}) and (\ref{1.16}) hold and $A_{\alpha}(\Sigma
;\Lambda)=2(\lambda_{\Lambda}+\overline{\gamma}_{\alpha})$.

(c) Assume (\ref{1.12}). If $\widehat{\gamma}_{\alpha}=0$, then (\ref{1.16})
becomes $\lambda_{\Lambda}^{+}\lambda_{\Lambda}>0$. This is true since
$\lambda_{\Lambda}>0$. If $\widehat{\gamma}_{\alpha}\neq0$, then
$\lambda_{\Lambda}^{+}+\widehat{\gamma}_{\alpha}^{2}\geq(\alpha-2)^{2}%
+\widehat{\gamma}_{\alpha}^{2}$ and $\lambda_{\Lambda}+\widehat{\gamma
}_{\alpha}^{2}\geq\widehat{\gamma}_{\alpha}^{2}$. So the left hand side of
(\ref{1.16}) is larger than or equal to $(\alpha-2)^{2}\widehat{\gamma
}_{\alpha}^{2}+\widehat{\gamma}_{\alpha}^{4}>(\alpha-2)^{2}\widehat{\gamma
}_{\alpha}^{2}$.

(d) This follows from $2(\lambda_{\Lambda}+\overline{\gamma}_{\alpha
})-(\lambda_{\Lambda}+\lambda_{\Lambda}^{+}+2\gamma_{\alpha})=(\alpha
-2)^{2}-(\lambda_{\Lambda}^{+}-\lambda_{\Lambda})$.
\end{proof}

\begin{proof}
[Proof of Theorem \ref{T2}](i) Assume (\ref{1.16}). By Lemma \ref{L6}(b), the
minimum in (\ref{1.13}) is attained only at $\lambda_{\Lambda}$. So%
\begin{equation}
\mu\left(  \lambda_{\Lambda}+\widehat{\gamma}_{\alpha}^{2}\right)  =\left(
\lambda_{\Lambda}+\gamma_{\alpha}\right)  ^{2}. \label{4.2}%
\end{equation}

We first show that $\mu<A_{\alpha}(\Sigma;\Lambda)$. By Lemma \ref{L4},%
\[
2(\lambda_{\Lambda}+\overline{\gamma}_{\alpha})-\mu=\frac{p_{\alpha}%
(\lambda_{\Lambda})}{\lambda_{\Lambda}+\widehat{\gamma}_{\alpha}^{2}}>0,
\]
since $p_{\alpha}(\lambda_{\Lambda})>0$ unless $\lambda_{\Lambda
}=\widehat{\gamma}_{\alpha}=0$, which is excluded by the assumption
$\lambda_{\Lambda}+\widehat{\gamma}_{\alpha}^{2}>0$. If $\lambda_{\Lambda}^{+}<\infty$, then, since
the minimum in (\ref{1.13}) is attained only at $\lambda_{\Lambda}$, we have%
\begin{align*}
0  &  <\left(  \lambda_{\Lambda}^{+}+\widehat{\gamma}_{\alpha}^{2}\right)
\left(  \frac{(\lambda_{\Lambda}^{+}+\gamma_{\alpha})^{2}}{\lambda_{\Lambda
}^{+}+\widehat{\gamma}_{\alpha}^{2}}-\mu\right)  =(\lambda_{\Lambda}%
^{+}+\gamma_{\alpha})^{2}-(\lambda_{\Lambda}+\gamma_{\alpha})^{2}-\mu\left(
\lambda_{\Lambda}^{+}-\lambda_{\Lambda}\right) \\
&  =\left(  \lambda_{\Lambda}^{+}-\lambda_{\Lambda}\right)  \left(
\lambda_{\Lambda}^{+}+\lambda_{\Lambda}+2\gamma_{\alpha}-\mu\right)  ,
\end{align*}
where we used (\ref{4.2}). So $\lambda_{\Lambda}+\lambda_{\Lambda}^{+}%
+2\gamma_{\alpha}>\mu$. Therefore $\mu<A_{\alpha}(\Sigma;\Lambda)$.

Now let $A,B$ be such that (\ref{1.14}) and (\ref{1.15}) hold for all $u\in
C_{0}^{2}(C_{\Sigma};\Lambda)$. The inequality (\ref{1.15}) can be written as%
\[
(A-\mu)\int_{C_{\Sigma}}|x|^{\alpha-2}|\nabla u|^{2}dx\geq B\int_{C_{\Sigma}%
}|x|^{\alpha-4}|u|^{2}dx.
\]
By Lemma \ref{L3}, $A\geq\mu$ and $B\leq(A-\mu)(\lambda_{\Lambda}%
+\widehat{\gamma}_{\alpha}^{2})$. On the other hand, by Proposition \ref{P1}
applied to (\ref{1.14}), we have $q_{\lambda_{\Lambda}}(0)\geq0$. By
(\ref{4.2}), this means%
\[
B\geq A\left(  \lambda_{\Lambda}+\widehat{\gamma}_{\alpha}^{2}\right)
-(\lambda_{\Lambda}+\gamma_{\alpha})^{2}=\left(  A-\mu\right)  \left(
\lambda_{\Lambda}+\widehat{\gamma}_{\alpha}^{2}\right)  .
\]
Therefore $B=(A-\mu)(\lambda_{\Lambda}+\widehat{\gamma}_{\alpha}^{2})$. By
(\ref{4.2}), we have $-B=\left(  \lambda_{\Lambda}+\gamma_{\alpha}\right)
^{2}-\left(  \lambda_{\Lambda}+\widehat{\gamma}_{\alpha}^{2}\right)  A$. So
(\ref{1.14}) is exactly (\ref{1.10}) with $s=-A$. By Corollary \ref{C1}, we
get $A\leq A_{\alpha}(\Sigma;\Lambda)$.

Conversely, let $\mu\leq A\leq A_{\alpha}(\Sigma;\Lambda)$ and
$B=(A-\mu)(\lambda_{\Lambda}+\widehat{\gamma}_{\alpha}^{2})$. As above,
(\ref{1.14}) is (\ref{1.10}) with $s=-A$, so it holds by Corollary \ref{C1}.
Also, (\ref{1.15}) holds by Lemma \ref{L3}. The last statement follows from
Lemma \ref{L6}(d) and (\ref{2.18}).

(ii) Assume that (\ref{1.16}) does not hold. By Lemma \ref{L6}(b), there is
$\lambda^{\ast}\in\Lambda$ such that $\lambda^{\ast}>\lambda_{\Lambda}$ and%
\[
\mu=\frac{(\lambda^{\ast}+\gamma_{\alpha})^{2}}{\lambda^{\ast}%
+\widehat{\gamma}_{\alpha}^{2}}.
\]
Let $A,B$ be such that (\ref{1.14}) and (\ref{1.15}) hold for all $u\in
C_{0}^{2}(C_{\Sigma};\Lambda)$. As in (i), we have $A\geq\mu$ and $B\leq
(A-\mu)(\lambda_{\Lambda}+\widehat{\gamma}_{\alpha}^{2})$. By Proposition
\ref{P1}, $q_{\lambda^{\ast}}(0)\geq0$, that is,%
\[
B\geq A\left(  \lambda^{\ast}+\widehat{\gamma}_{\alpha}^{2}\right)
-(\lambda^{\ast}+\gamma_{\alpha})^{2}=\left(  A-\mu\right)  \left(
\lambda^{\ast}+\widehat{\gamma}_{\alpha}^{2}\right)  .
\]
Hence $(A-\mu)(\lambda^{\ast}-\lambda_{\Lambda})\leq0$. So $A=\mu$, and then
$0\leq B\leq0$. Finally, $A=\mu$ and $B=0$ satisfy (\ref{1.14}) and
(\ref{1.15}) by Lemma \ref{L5}.
\end{proof}

\begin{proof}
[Proof of Corollary \ref{C2}]Let $\Sigma=\mathbb{S}^{N-1}$ and $\Lambda
=\Lambda_{\Sigma}$. Then $C_{0}^{2}(C_{\Sigma};\Lambda)=C_{c}^{2}%
(\mathbb{R}^{N}\setminus\{0\})$, which contains $C_{0}^{\infty}(\mathbb{R}%
^{N}\setminus\{0\})$. The only test functions in the proofs of Lemma \ref{L3}
and Proposition \ref{P1} are the functions $u_{R}$, which are smooth when
$\Sigma=\mathbb{S}^{N-1}$. Therefore Lemma \ref{L3}, Proposition \ref{P1},
Lemma \ref{L5}, Theorem \ref{T1}, Corollary \ref{C1} and Theorem \ref{T2}
remain true when $C_{0}^{2}(C_{\Sigma};\Lambda)$ is replaced by $C_{0}%
^{\infty}(\mathbb{R}^{N}\setminus\{0\})$. In particular, $A_{N,\alpha}%
=\mu_{\alpha}(\Sigma;\Lambda)$ when $\widehat{\gamma}_{\alpha}\neq0$.

We have $\lambda_{\Lambda}=0$ and $\lambda_{\Lambda}^{+}=N-1$. Since
$2\overline{\gamma}_{\alpha}=\frac{(N-2)^{2}+(\alpha-2)^{2}}{2}$ and
$2\gamma_{\alpha}=\frac{(N-2)^{2}-(\alpha-2)^{2}}{2}$, the minimum in (a) is
$A_{\alpha}(\Sigma;\Lambda)$. Moreover, $\gamma_{\alpha}=\widehat{\gamma
}_{\alpha}\frac{N-\alpha}{2}$. Hence%
\[
\gamma_{\alpha}^{2}+\widehat{\gamma}_{\alpha}^{2}s=\left(  \frac{N+\alpha
-4}{4}\right)  ^{2}\left(  (N-\alpha)^{2}+4s\right)  ,
\]
which is the constant in (\ref{1.4}). Therefore (a) follows from Corollary
\ref{C1}. If $(\alpha-2)^{2}\leq N-1$, the minimum in (a) is $\frac
{(N-2)^{2}+(\alpha-2)^{2}}{2}$. Otherwise it is $N-1+\frac{(N-2)^{2}%
-(\alpha-2)^{2}}{2}$. These are exactly the ranges in (\ref{1.5}).

For (b), we note that $\widehat{\gamma}_{\alpha}\neq0$ since $\alpha\neq4-N$.
So $A_{N,\alpha}=\mu_{\alpha}(\Sigma;\Lambda)$, and by (\ref{1.13}) with
$\lambda=0$, $A_{N,\alpha}\leq\frac{\gamma_{\alpha}^{2}}{\widehat{\gamma
}_{\alpha}^{2}}=\frac{(N-\alpha)^{2}}{4}$. Now (\ref{1.16}) becomes
$N-1+\widehat{\gamma}_{\alpha}^{2}>(\alpha-2)^{2}$. If this holds, then by
Lemma \ref{L6}(b), $\mu_{\alpha}(\Sigma;\Lambda)=\frac{(N-\alpha)^{2}}{4}$.
So (b) follows from Theorem \ref{T2}.

For (c), let $\alpha=0$. Then $\widehat{\gamma}_{0}^{2}=\frac{(N-4)^{2}}{4}$.
If $N\neq4$, the condition in (b) becomes $N-1+\frac{(N-4)^{2}}{4}>4$, that
is, $N^{2}-4N-4>0$. This holds for $N\geq5$ and does not hold for $N=2,3$. For
$N\geq5$, we also have $(\alpha-2)^{2}=4\leq N-1$, so $A_{0}(\Sigma
;\Lambda)=\frac{(N-2)^{2}+4}{2}=\frac{N^{2}-4N+8}{2}$. Then (c) follows from
(b) for $N\neq4$, since $\mu_{0}(\Sigma;\Lambda)=A_{N,0}$.
Here, by (\ref{1.13}), $A_{2,0}=\min_{k\geq0}\frac{(k^{2}-1)^{2}}{k^{2}+1}=0$,
attained at $k=1$, and $A_{3,0}=\min_{k\geq0}\frac{(k(k+1)-\frac{3}{4})^{2}%
}{k(k+1)+\frac{1}{4}}=\frac{25}{36}$, attained at $k=1$.
It remains to consider $N=4$ and $\alpha=0$. Then $\widehat{\gamma}%
_{0}=\gamma_{0}=0$, $\overline{\gamma}_{0}=2$ and $A_{4,0}=3$ (see
\cite{Bec08, GM11}). This value also follows from Proposition \ref{P1} with
$B=0$. Indeed, in this case $q_{\lambda}(X)=X^{2}+(2\lambda+4-A)X+\lambda
(\lambda-A)$. If $A\leq3$, then all the coefficients are nonnegative for
every $\lambda\in\Lambda_{\Sigma}=\{0,3,8,\dots\}$. If $A>3$, then
$q_{3}(0)=3(3-A)<0$. Let $A,B$ be such that the two inequalities in (b) hold with
$\frac{(N-\alpha)^{2}}{4}$ replaced by $A_{4,0}=3$. Since $\lambda_{\Lambda}%
+\widehat{\gamma}_{0}^{2}=0$, Lemma \ref{L3} gives $A\geq3$ and $B\leq0$. On the other hand,
Proposition \ref{P1} with $\lambda=3\in\Lambda$ and $X=0$ gives $q_{3}%
(0)=9-3A+B\geq0$. So $B\geq3(A-3)\geq0$. Hence $B=0$ and $A=3$.
\end{proof}

\begin{proof}
[Proof of Corollary \ref{C3}]Let $N=3$ and $\alpha=0$. Then $\gamma
_{0}=-\frac{3}{4}$, $\overline{\gamma}_{0}=\frac{5}{4}$, $\widehat{\gamma}%
_{0}^{2}=\frac{1}{4}$ and $\Lambda_{\Sigma}=\{0,2,6,12,\dots\}$. Let
$s\geq-\frac{5}{2}$. For $\lambda\in\Lambda_{\Sigma}$ we have $2\lambda
+2\overline{\gamma}_{0}+s\geq0$, so $k_{\lambda}(s)=\left(  \lambda-\frac
{3}{4}\right)  ^{2}+\left(  \lambda+\frac{1}{4}\right)  s$. In particular,%
\[
k_{0}(s)=\frac{9+4s}{16},\qquad k_{2}(s)=\frac{25+36s}{16},
\]
and, for $\lambda\geq6$,%
\[
k_{\lambda}(s)-k_{2}(s)=(\lambda-2)\left(  \lambda+\frac{1}{2}+s\right)  >0.
\]
Since $k_{2}(s)-k_{0}(s)=2s+1$, the minimum of $k_{\lambda}(s)$ is $k_{0}(s)$
when $s\geq-\frac{1}{2}$, and $k_{2}(s)$ when $s\leq-\frac{1}{2}$. The result
follows from Theorem \ref{T1}, as in the proof of Corollary \ref{C2}. The last inequality is the case $s=-\frac{5}%
{2}$, where $k_{2}(-\frac{5}{2})=-\frac{65}{16}$.
\end{proof}

\begin{proof}
[Proof of Corollary \ref{C4}]Let $\Sigma$ be a half-sphere. The Dirichlet
eigenfunctions of $-\Delta_{\sigma}$ on $\Sigma$ are the restrictions of the
spherical harmonics which are odd with respect to the reflection across
$\partial\Sigma$. So $\Lambda_{\Sigma}=\{j(j+N-2):j\geq1\}$, $\lambda
_{\Lambda}=N-1$ and $\lambda_{\Lambda}^{+}=2N$. When $\alpha=0$, we have
$\gamma_{0}=\frac{N(N-4)}{4}$, $\overline{\gamma}_{0}=\frac{(N-2)^{2}+4}{4}$
and $\widehat{\gamma}_{0}^{2}=\frac{(N-4)^{2}}{4}$. Hence $\lambda_{\Lambda
}+\widehat{\gamma}_{0}^{2}=\frac{N^{2}-4N+12}{4}>0$,%
\[
2\left(  \lambda_{\Lambda}+\overline{\gamma}_{0}\right)  =\frac{N^{2}+4}%
{2}\quad\text{and}\quad\lambda_{\Lambda}+\lambda_{\Lambda}^{+}+2\gamma
_{0}=\frac{N^{2}+2N-2}{2}.
\]
So (\ref{1.12}) holds if and only if $N\geq3$. In this case $A_{0}%
(\Sigma;\Lambda)=\frac{N^{2}+4}{2}$. When $N=2$, $A_{0}(\Sigma;\Lambda)=3$.
By Lemma \ref{L6}(c), (\ref{1.16}) holds for $N\geq3$. When $N=2$,
(\ref{1.16}) becomes $(4+1)(1+1)>4$, which is true. By Lemma \ref{L6}(b),%
\[
\mu_{0}(\Sigma;\Lambda)=\frac{(\lambda_{\Lambda}+\gamma_{0})^{2}}%
{\lambda_{\Lambda}+\widehat{\gamma}_{0}^{2}}=\frac{(N^{2}-4)^{2}}%
{4(N^{2}-4N+12)}.
\]
When $N\geq3$, by Theorem \ref{T2}(i), the constant of the zero order term is%
\begin{align*}
p_{0}(N-1)  &  =(N-1)^{2}+\left(  4+\frac{(N-4)^{2}}{2}\right)  (N-1)+\frac
{(N-4)^{4}}{16}\\
&  =\frac{N^{4}-8N^{3}+40N^{2}-32N+80}{16}.
\end{align*}
When $N=2$, we have $\mu_{0}(\Sigma;\Lambda)=0$ and $\lambda_{\Lambda
}+\widehat{\gamma}_{0}^{2}=2$. So the constant of the zero order term is
$(3-0)\cdot2=6$. The optimality follows from Theorem \ref{T2}(i).
\end{proof}

\section{Proof of Theorem \ref{T3}}\label{S5}

\begin{proof}
[Proof of Theorem \ref{T3}]By (\ref{2.3}), (\ref{2.6}) and (\ref{2.7}),%
\begin{align*}
&  \int_{C_{\Sigma}}|x|^{\alpha}|\mathcal{R}_{2}u|^{2}dx+s\int_{C_{\Sigma}%
}|x|^{\alpha-2}|\mathcal{R}u|^{2}dx-\left(  \gamma_{\alpha}^{2}%
+\widehat{\gamma}_{\alpha}^{2}s\right)  \int_{C_{\Sigma}}|x|^{\alpha-4}%
|u|^{2}dx\\
&  =\sum_{j}\int_{\mathbb{R}}\left[  |y_{j}^{\prime\prime}|^{2}+\left(
2\overline{\gamma}_{\alpha}+s\right)  |y_{j}^{\prime}|^{2}\right]  dt.
\end{align*}
Then (\ref{1.18}) follows from (\ref{2.8}) and (\ref{2.9}).

(a) Let $q(X)=X^{2}+(2\overline{\gamma}_{\alpha}+s)X+\gamma_{\alpha}%
^{2}+\widehat{\gamma}_{\alpha}^{2}s-K$. By (\ref{2.3}), (\ref{2.6}) and
(\ref{2.7}),%
\begin{align*}
&  \int_{C_{\Sigma}}|x|^{\alpha}|\mathcal{R}_{2}u|^{2}dx+s\int_{C_{\Sigma}%
}|x|^{\alpha-2}|\mathcal{R}u|^{2}dx-K\int_{C_{\Sigma}}|x|^{\alpha-4}%
|u|^{2}dx\\
&  =\sum_{j}\int_{\mathbb{R}}\left[  |y_{j}^{\prime\prime}|^{2}+\left(
2\overline{\gamma}_{\alpha}+s\right)  |y_{j}^{\prime}|^{2}+\left(
\gamma_{\alpha}^{2}+\widehat{\gamma}_{\alpha}^{2}s-K\right)  |y_{j}%
|^{2}\right]  dt=\frac{1}{2\pi}\sum_{j}\int_{\mathbb{R}}q(\xi^{2}%
)|\widehat{y_{j}}(\xi)|^{2}d\xi.
\end{align*}
So the inequality holds if $q\geq0$ on $[0,\infty)$. Conversely, as in the
proof of Proposition \ref{P1}, we use the test functions $u_{R}%
(x)=|x|^{-\widehat{\gamma}_{\alpha}}y_{R}(-\log|x|)\varphi_{1}(x/|x|)$, and we
get $q(\tau^{2})\geq0$ for all $\tau\geq0$. Hence the inequality holds if and
only if $q\geq0$ on $[0,\infty)$, that is,%
\[
K\leq\gamma_{\alpha}^{2}+\widehat{\gamma}_{\alpha}^{2}s-\frac{1}{4}\left[
\left(  2\overline{\gamma}_{\alpha}+s\right)  _{-}\right]  ^{2}.
\]
The case $K=\gamma_{\alpha}^{2}+\widehat{\gamma}_{\alpha}^{2}s$ is allowed if
and only if $2\overline{\gamma}_{\alpha}+s\geq0$.

(b) Let $\widehat{\gamma}_{\alpha}\neq0$. Since $\gamma_{\alpha}%
=\widehat{\gamma}_{\alpha}\frac{N-\alpha}{2}$, we have $\gamma_{\alpha}%
^{2}=\widehat{\gamma}_{\alpha}^{2}\frac{(N-\alpha)^{2}}{4}$. As in Lemma
\ref{L3}, by (\ref{2.3}) and (\ref{2.6}), the inequality%
\[
C\int_{C_{\Sigma}}|x|^{\alpha-2}|\mathcal{R}u|^{2}dx\geq D\int_{C_{\Sigma}%
}|x|^{\alpha-4}|u|^{2}dx,\qquad u\in C_{0}^{2}(C_{\Sigma}),
\]
holds if and only if $C\geq0$ and $D\leq C\widehat{\gamma}_{\alpha}^{2}$. By
(a) with $K=0$ and $s=-C$, the inequality $\int_{C_{\Sigma}}|x|^{\alpha}|\mathcal{R}%
_{2}u|^{2}dx\geq C\int_{C_{\Sigma}}|x|^{\alpha-2}|\mathcal{R}u|^{2}dx$ holds if and only if
$X^{2}+(2\overline{\gamma}_{\alpha}-C)X+\gamma_{\alpha}^{2}-\widehat{\gamma
}_{\alpha}^{2}C\geq0$ for $X\geq0$. Taking $X=0$, we need $C\leq
\frac{(N-\alpha)^{2}}{4}$. Conversely, this condition is enough since
$2\overline{\gamma}_{\alpha}-\frac{(N-\alpha)^{2}}{4}=\widehat{\gamma}%
_{\alpha}^{2}>0$. So the optimal constant is $\frac{(N-\alpha)^{2}}{4}$.

Now let $A,B$ be such that the two inequalities in (b) hold. The second one
gives $A\geq\frac{(N-\alpha)^{2}}{4}$ and $B\leq\left(  A-\frac{(N-\alpha
)^{2}}{4}\right)  \widehat{\gamma}_{\alpha}^{2}$. By (a) with $s=-A$ and
$K=-B$, and taking $X=0$, the first one gives $B\geq\widehat{\gamma}_{\alpha
}^{2}A-\gamma_{\alpha}^{2}=\left(  A-\frac{(N-\alpha)^{2}}{4}\right)
\widehat{\gamma}_{\alpha}^{2}$. So $B=\left(  A-\frac{(N-\alpha)^{2}}%
{4}\right)  \widehat{\gamma}_{\alpha}^{2}$, that is, $-B=\gamma_{\alpha}%
^{2}+\widehat{\gamma}_{\alpha}^{2}s$ with $s=-A$. By (a), this holds if and
only if $A\leq2\overline{\gamma}_{\alpha}$. The converse follows from (a) and
from the first order inequality above.
\end{proof}

\section{Partially antisymmetric functions and further comments}\label{S6}

\subsection*{Partially antisymmetric functions}

We prove Corollary \ref{C5}. Let $2\leq m\leq N$, $k=\frac{m(m-1)}{2}$, and
let $u\in C_{c}^{2}(\mathbb{R}^{N}\setminus\{0\})$ be $m$-antisymmetric. By
\cite{JTFY} (see also \cite{LamLe}), $u$ has no spherical harmonics of degree
less than $k$. Hence $u\in C_{0}^{2}(C_{\Sigma};\Lambda_{k})$ with $\Sigma=\mathbb{S}%
^{N-1}$. More generally, $C_{0}^{2}(C_{\Sigma};\Lambda_{k})$ is the class of
functions without spherical harmonics of degree less than $k$ studied in
\cite{BC25, LamLe}. Let $\Lambda=\Lambda_{k}$. We have $\lambda_{\Lambda
}=k(k+N-2)$ and $\lambda_{\Lambda}^{+}=(k+1)(k+N-1)$, so that $\lambda
_{\Lambda}^{+}-\lambda_{\Lambda}=2k+N-1$, and (\ref{1.12}) becomes
$2k+N-1\geq(\alpha-2)^{2}$.

Let $\alpha=0$ and $n=N-2+2k$. Then $(\alpha-2)^{2}=4\leq2k+N-1$ for all
$N\geq3$ and $k\geq1$, so (\ref{1.12}) holds. Moreover, $\gamma_{0}%
=\frac{N(N-4)}{4}$, $\overline{\gamma}_{0}=\frac{(N-2)^{2}+4}{4}$ and
$\widehat{\gamma}_{0}^{2}=\frac{(N-4)^{2}}{4}$. Direct computations give%
\[
\lambda_{\Lambda}+\gamma_{0}=\frac{n^{2}-4}{4},\qquad\lambda_{\Lambda
}+\widehat{\gamma}_{0}^{2}=\frac{n^{2}-4N+12}{4}>0,\qquad2\left(
\lambda_{\Lambda}+\overline{\gamma}_{0}\right)  =\frac{n^{2}+4}{2}.
\]
Hence $A_{0}(\Sigma;\Lambda)=\frac{n^{2}+4}{2}$, and by Lemma \ref{L6}(c),
(\ref{1.16}) holds and%
\[
\mu_{0}(\Sigma;\Lambda)=\frac{(\lambda_{\Lambda}+\gamma_{0})^{2}}%
{\lambda_{\Lambda}+\widehat{\gamma}_{0}^{2}}=\frac{(n^{2}-4)^{2}}%
{4(n^{2}-4N+12)}.
\]
The inequalities in Corollary \ref{C5}(a) and (b) now follow from Corollary
\ref{C1} and Theorem \ref{T2}(i), since%
\[
\left(  A_{0}(\Sigma;\Lambda)-\mu_{0}(\Sigma;\Lambda)\right)  \left(
\lambda_{\Lambda}+\widehat{\gamma}_{0}^{2}\right)  =\frac{(n^{2}%
+4)(n^{2}-4N+12)}{8}-\frac{(n^{2}-4)^{2}}{16}.
\]

It remains to prove the optimality statements in the class of
$m$-antisymmetric functions, which is smaller than $C_{0}^{2}(C_{\Sigma
};\Lambda)$. In the proofs of Theorem \ref{T1}, Corollary \ref{C1} and
Theorem \ref{T2}(i), the optimality comes from Lemma \ref{L3} and
Proposition \ref{P1}, that is, from testing with functions of the form
$|x|^{-\widehat{\gamma}_{\alpha}}y(-\log|x|)\varphi(x/|x|)$, where
$\varphi\in H_{\lambda}$ and $\int_{\Sigma}|\varphi|^{2}d\sigma=1$. The
proofs of Lemma \ref{L3} and Proposition \ref{P1} work for every such
$\varphi$, not only for the basis functions $\varphi_{j}$. Moreover, only
$\lambda=\lambda_{\Lambda}$ and $\lambda=\lambda_{\Lambda}^{+}$ are needed.
Indeed, the second part of Theorem \ref{T1} only involves these two values,
and the proof of Theorem \ref{T2}(i) uses Lemma \ref{L3} and Proposition
\ref{P1} with $\lambda=\lambda_{\Lambda}$, together with Corollary \ref{C1}.
So it is enough to find $m$-antisymmetric harmonic polynomials of degrees
$k$ and $k+1$. For degree $k$, we take the Vandermonde polynomial $V(x)=\prod_{1\leq
i<j\leq m}(x_{j}-x_{i})$. For degree $k+1$, we take $x_{N}V(x)$ if $m<N$, and
$(x_{1}+\cdots+x_{N})V(x)$ if $m=N$. These polynomials are
$m$-antisymmetric. They are harmonic, since $V$ is harmonic, $\partial
_{N}V=0$ when $m<N$, and $\sum_{i=1}^{N}\partial_{i}V=0$. Here $V$ is harmonic
because $\Delta V$ is an $m$-antisymmetric polynomial of degree less than
$k$, and every such polynomial is zero, being divisible by $V$. This completes the proof of
Corollary \ref{C5}. The same argument gives the optimality statements of
Corollary \ref{C1} for every $\alpha$, and those of Theorem \ref{T2}(i) for
every $\alpha$ such that (\ref{1.16}) holds.

\subsection*{The Dirichlet case}

When $\Sigma\neq\mathbb{S}^{N-1}$, we can also consider the smaller class
$C_{0}^{2}(C_{\Sigma};\Lambda)\cap C_{c}^{2}(C_{\Sigma})$. For functions in
this class, both $u$ and $\nabla u$ vanish on $\partial C_{\Sigma}$. This is
the Dirichlet case in \cite{BC25}. All the inequalities in Section \ref{S1} still hold in this class. However, our test functions have
the form $|x|^{-\widehat{\gamma}_{\alpha}}y(-\log|x|)\varphi(x/|x|)$, and
their normal derivatives do not vanish on $\partial C_{\Sigma}$. So our proof
of the optimality does not work in this case. It was conjectured in
\cite{BC25} that the optimal Hardy-Rellich constant is larger in the Dirichlet
case. We think that the numbers $A_{\alpha}(\Sigma;\Lambda)$ may also change
in this case. To compute them, a different method is needed.

\subsection*{\texorpdfstring{The case $s<-A_{\alpha}(\Sigma;\Lambda)$}{The case s < -A}}

By Theorem \ref{T1}, when $s<-A_{\alpha}(\Sigma;\Lambda)$, the best constant
of the zero order term is not linear in $s$. It is the minimum of the
functions $k_{\lambda}(s)$, $\lambda\in\Lambda$. Therefore the
Schmincke-type inequality (\ref{1.10}) can be extended to
$s<-A_{\alpha}(\Sigma;\Lambda)$ if we use a smaller constant for the zero
order term, as in Corollary \ref{C3}. This explains the change observed for
$N=3$ in \cite[Theorem 3.19]{GPPS25}.

\subsection*{One eigenvalue}

In Corollary \ref{C1} and Theorem \ref{T2}(i), only the two smallest
elements of $\Lambda$ appear in the constants. In particular, assume that $\Lambda$ has only one element $\lambda$,
that is, $u(r\cdot)\in H_{\lambda}$ for all $r>0$. Then (\ref{1.12}) always
holds. In this case, by Corollary \ref{C1}, the Schmincke-type inequality
(\ref{1.10}) holds if and only if $s\geq-2(\lambda+\overline{\gamma}_{\alpha
})$, for all $\alpha$ and all cones. If moreover $\lambda+\widehat{\gamma
}_{\alpha}^{2}>0$, then by Theorem \ref{T2} the largest constant of the first
order term is $2(\lambda+\overline{\gamma}_{\alpha})$.

\medskip
\noindent\textbf{Acknowledgements}. This research is funded by University of Finance -- Marketing. The authors would like to thank the anonymous
referee for providing insightful comments and feedback, which greatly
strengthened the overall manuscript.

\end{document}